\documentclass[11pt,letterpaper]{article}
\usepackage[margin=0.7in]{geometry}
\usepackage{amsmath,amssymb,amsthm,mathtools}
\usepackage{times}
\usepackage{tikz}
\usepackage{microtype}
\usepackage[colorlinks=true,linkcolor=blue,citecolor=blue,urlcolor=blue]{hyperref}
\hypersetup{pdftitle={On the Wasserstein Distance Between Discrete and Continuous Harmonic Measure},
 pdfauthor={David Pechersky, Yuval Peres}}
\newtheorem{theorem}{Theorem}[section]
\newtheorem{lemma}[theorem]{Lemma}
\newtheorem{corollary}[theorem]{Corollary}
\newtheorem{conjecture}{Conjecture}[section]
\newcommand{\R}{\mathbb R}
\newcommand{\Z}{\mathbb Z}

\newcommand{\E}{\mathbb E}
\newcommand{\PP}{\mathbb P}
\newcommand{\dd}{\mathrm d}
\newcommand{\ind}{\mathbf 1}
\DeclareMathOperator{\diam}{diam}

\numberwithin{equation}{section}
\title{On the Wasserstein Distance Between the Exit Measures of Simple Random Walk and Brownian Motion from a Ball in $\mathbb{R}^{d}$}
\author{David Pechersky, Yuval Peres}
\date{December 2026}
\begin{document}
\maketitle
\section{Introduction}
Let $(S_n)_{n\geq0}$ be a simple random walk on $\Z^d$ and let $(B_t)_{t\geq0}$ be a standard Brownian motion in $d$ dimensions, both started at the origin. It is a classical fact in probability theory that, after suitable rescaling, simple random walk converges in law to Brownian motion:
\[
(n^{-1/2}S_{nt})_{t\geq0}\xrightarrow{(d)}(B_{t/d})_{t\geq0}.
\]
Here the walk is defined by linear interpolation at noninteger times, and convergence is with respect to the topology of local uniform convergence on $C([0,\infty);\R^d)$. The factor $d$ appears because one step of simple random walk has covariance matrix $d^{-1}I$.

Suppose $\Omega$ is a bounded domain in $\R^d$ containing the origin. For any $R\geq1$, let $\Omega_R$ be the new domain formed by scaling up $\Omega$ by a factor of $R$:
\[
\Omega_R:=\{x\in\R^d:x/R\in\Omega\}.
\]
For a domain $D$, let $\tau_D:=\inf\{n\geq0:S_n\notin D\}$ and $T_D:=\inf\{t\geq0:B_t\notin D\}$ be the exit times of the walk and Brownian motion, respectively. Because Brownian motion is scale-invariant up to reparametrization,
\[
B_{T_\Omega}\stackrel{(d)}=R^{-1}B_{T_{\Omega_R}}.
\]
For domains with sufficiently regular boundary, for instance bounded convex domains or bounded domains with $C^2$ boundary, the invariance principle also gives convergence of the exit locations:
\[
R^{-1}S_{\tau_{\Omega_R}}\xrightarrow{(d)}B_{T_\Omega},\qquad R\longrightarrow\infty.
\]
The time change in the invariance principle does not affect the exit location.

Once we know that we have convergence, the next question to ask is: what is the rate? Write $\mu_{\Omega_R}$ for the law of $S_{\tau_{\Omega_R}}$ and $\nu_{\Omega_R}$ for the law of $B_{T_{\Omega_R}}$. We are interested in the $R$-dependence of the distance between these measures for a natural choice of metric. One such metric is Wasserstein-$p$ distance. For $1\leq p<\infty$, and probability measures $\mu,\nu$ on $\R^d$, let $\Pi(\mu,\nu)$ be the set of their couplings and define
\[
W_p(\mu,\nu):=\inf_{\pi\in\Pi(\mu,\nu)}
\left(\int_{\R^d\times\R^d}|x-y|^p\,\pi(\dd x,\dd y)\right)^{1/p}.
\]
Because $L^p$-norms are weakly increasing in $p$, the same is true of Wasserstein-$p$ distance. Taking the limit as $p\to\infty$ gives
\[
W_\infty(\mu,\nu):=\lim_{p\to\infty}W_p(\mu,\nu)
=\inf_{\substack{X\sim\mu,\;Y\sim\nu\\\text{jointly distributed}}}
\operatorname*{ess\,sup}|X-Y|.
\]
All the measures considered in this paper have bounded support.

Random walks, Brownian motion, and their exit measures are some of the most well-studied objects in probability theory. Consequently, one can obtain preliminary bounds by combining classical estimates. For example, the multidimensional strong approximation theorem of Zaitsev \cite{Zaitsev} gives, for each fixed $d$, a coupling such that
\begin{equation}\label{eq:kmt}
\PP\left(\max_{0\leq t\leq n}|S_t-B_{t/d}|>C_d\log(n+1)+s\right)
\leq C_d e^{-c_ds},\qquad s\geq0.
\end{equation}
The theorem first gives this estimate at integer times; the usual Gaussian bound for Brownian bridges extends it to the interpolated paths, after changing the constants. In particular, for every $\alpha>0$,
\begin{equation}\label{eq:kmt-polynomial}
\PP\left(\max_{0\leq t\leq n}|S_t-B_{t/d}|>C_{\alpha,d}\log(n+1)\right)
\leq C_{\alpha,d}n^{-\alpha}.
\end{equation}

Suppose now that $\Omega$ is bounded and convex. The martingales $|S_n|^2-n$ and $|B_t|^2-dt$ give
\[
\E\tau_{\Omega_R}\leq(R\diam(\Omega)+1)^2,
\qquad d\E T_{\Omega_R}\leq R^2\diam(\Omega)^2.
\]
Thus, if we couple the processes up to a deterministic time of order $R^4$, both have exited by this time, and remain within $C_{\Omega,d}\log(2R)$ of one another until then, except on an event of probability $O_{\Omega,d}(R^{-2})$.

Closeness of the paths does not immediately imply the same closeness of their exit locations: after one process exits, the other can still move along the boundary. To control this extra motion, use the half-space estimate in Lemma~\ref{lem:half-space} and its Brownian analogue. A process started at distance at most $L$ from the boundary of a convex domain travels distance $r$ before exiting with probability at most $C_d(L+1)/r$. Indeed, a supporting hyperplane places the domain inside a half-space, so that it suffices to prove the corresponding assertion there.

There is a small stopping-time issue in applying this observation to a strong approximation coupling. The two processes need not be jointly Markov. We therefore apply the strong Markov property separately, at each process's own first entrance into the boundary layer of width $2C_{\Omega,d}\log(2R)$. For the walk this entrance is taken at an integer time. We compare times using the slowed Brownian motion $B_{t/d}$, whose exit time in this clock is $dT_{\Omega_R}$. On the event of pathwise closeness, both layer entrance times precede the earlier exit time. Indeed, if Brownian motion exits between two walk times, the preceding walk vertex is within the coupling error plus one of that boundary point; the doubled layer width absorbs this extra unit. The analogous assertion when the walk exits first is immediate.

Except with probability $C_{\Omega,d}\log(2R)/r$, each process stays within distance $r$ of its own entrance point until exiting. For the walk, enlarge the supporting half-space by two lattice units when applying Lemma~\ref{lem:half-space}; this includes its final exit jump, exactly as in Appendix~\ref{app:axis-halfspace}. Comparing the two paths at the earlier exit time then bounds the distance between their exit locations by $4r+C_{\Omega,d}\log(2R)$. This proves, after changing the constant,
\begin{equation}\label{eq:crude-tail}
\PP\bigl(|S_{\tau_{\Omega_R}}-B_{T_{\Omega_R}}|>r\bigr)
\leq C_{\Omega,d}\min\left\{1,\frac{\log(2R)}{r}\right\}.
\end{equation}
The exceptional event of probability $O_{\Omega,d}(R^{-2})$ is absorbed in this estimate, since the distance on the left is at most $R\diam(\Omega)+1$. This is the same boundary-layer argument used for balls in \cite[Section~7.7]{LawlerLimic}.

Integrating~\eqref{eq:crude-tail} gives
\[
\E|S_{\tau_{\Omega_R}}-B_{T_{\Omega_R}}|
\leq C_{\Omega,d}\bigl(\log(2R)\bigr)^2.
\]
Since the distance in this coupling is bounded by $C_\Omega R$, for every $1\leq p<\infty$ we obtain
\begin{equation}\label{eq:crude-wasserstein}
W_p(\mu_{\Omega_R},\nu_{\Omega_R})
\leq C_{\Omega,d} R^{1-1/p}\bigl(\log(2R)\bigr)^{2/p}.
\end{equation}
For bounded, simply connected planar grid domains, a related argument replaces the half-space estimate by the Beurling estimate and gives a square-root tail; see \cite{LawlerMakarov} and \cite[Proposition~7.7.2]{LawlerLimic}. These bounds illustrate the limitation of coupling the entire paths. In particular,~\eqref{eq:crude-wasserstein} gives only a bound of order $R$ when $p$ is large.

Related comparisons of harmonic measures have also been studied through weak asymptotic expansions. For bounded, simply connected planar domains with analytic boundary, Jiang and Kennedy~\cite{JiangKennedy} obtain a first-order correction, tested against smooth boundary functions, for continuous-state walks whose increments are uniform in a disk. The lattice increments considered here retain their preferred coordinate directions; the resulting boundary steps play a central role in our lower bound.

In this paper we obtain sharp bounds by coupling the exit measures directly, in the case where $\Omega$ is the unit ball. The dependence on $p$ is an essential part of the result.
\begin{theorem}\label{thm:main}
Suppose $d\geq2$, $1\leq p\leq\infty$, and $R\geq1$. Let $\mu_R^{(d)}$ be the exit measure of simple random walk on $\Z^d$ from $B(0,R)$, started at the origin, and let $\nu_R^{(d)}$ be the corresponding exit measure of standard $d$-dimensional Brownian motion. Then there exist constants $0<c_d<C_d$, depending only on $d$, such that
\begin{equation}\label{eq:main-bound}
c_d\min\{p,1+\log R\}\leq W_p(\mu_R^{(d)},\nu_R^{(d)})
\leq C_d\min\{p,1+\log R\}.
\end{equation}
\end{theorem}
The distance in this theorem is taken in $\R^d$. The discrete exit point satisfies $R\leq|S_{\tau_R}|<R+1$; it is not initially projected onto the sphere. Because Brownian motion is rotationally invariant, $\nu_R^{(d)}$ is uniform with respect to surface area on $\partial B(0,R)$. The additive $1$ in~\eqref{eq:main-bound} is needed when $R$ is close to $1$: at $R=1$ the discrete measure is atomic and differs from the uniform measure. For $R\geq2$, one can equivalently replace $1+\log R$ by $\log R$.

We expect that a similar conclusion holds in greater generality.
\begin{conjecture}
Suppose $d\geq2$, $1\leq p\leq\infty$, $R\geq1$, and $\Omega$ is a bounded domain in $\R^d$ containing the origin, with $C^2$ boundary. Then there exist constants $0<c_\Omega<C_\Omega$, depending only on $\Omega$, such that
\[
c_\Omega\min\{p,1+\log R\}\leq W_p(\mu_{\Omega_R},\nu_{\Omega_R})
\leq C_\Omega\min\{p,1+\log R\}.
\]
\end{conjecture}
This requires a more delicate argument, which we do not supply here.

The rest of the paper is organized as follows. In Section~2 we establish the notation and estimates for the discrete Green function and harmonic measure. Section~3 proves Theorem~\ref{thm:main} in dimension two, and Section~4 treats the higher-dimensional case. We separate the cases because the planar proof makes the main ideas especially transparent. For the upper bound, a small logarithmic potential gives a small cumulative discrepancy through the Hilbert transform; its boundedness from $L^\infty$ to BMO then gives the required moment estimates. In higher dimensions, the corresponding argument uses a tangential vector field on the sphere in place of the cumulative distribution function. For the lower bound, the key observation is that the lattice boundary has steps. A recessed part of the boundary screens the neighboring protruding part, creating a discrepancy that any coupling must transport across the boundary.

\section*{Statement on the Use of Generative AI} 

The results of this paper are the product of the authors' interaction with a large language model. Generative AI suggested the main ideas and the overall strategy for the proof of the main result, Theorem \ref{thm:main}. The role of the authors was to simplify some of the proofs and improve the exposition to make the results intelligible to humans. Generative AI was also used to generate images and edit the final manuscript. The authors take full responsibility for the contents of this work.  

\section{Preliminaries}
Suppose $d\geq2$, and write $\sigma_{d-1}:=|\partial B(0,1)|=2\pi^{d/2}/\Gamma(d/2)$ for the surface area of the unit sphere. For a function $f:U\to\R$, where $U\subseteq\Z^d$, if $U$ contains $x$ and all its $2d$ neighbors, the discrete Laplacian of $f$ at $x$ is
\[
\Delta^\square f(x):=\frac1{2d}\sum_{y:y\sim x}(f(y)-f(x)).
\]
If $\Delta^\square f(x)=0$, we say that $f$ is harmonic at $x$. Constants denoted by $c_d,C_d$ may change from one occurrence to the next, but depend only on $d$. When $d=2$ we usually omit the subscript. We write $A\lesssim_d B$ if $A\leq C_dB$, and $A\asymp_d B$ if both $A\lesssim_d B$ and $B\lesssim_d A$ hold.

For $d\geq3$, the potential kernel is the unique function $a:\Z^d\to\R$ satisfying
\begin{gather*}
a(0)=0,\qquad -\Delta^\square a=\ind_{\{0\}},\\
a(x)=\frac{d\Gamma(d/2)}{(d-2)\pi^{d/2}}|x|^{2-d}+k_d+O_d(|x|^{-d}),
\qquad |x|\longrightarrow\infty,
\end{gather*}
where $k_d$ depends only on $d$. For $d=2$, the corresponding conditions are
\[
a(0)=0,\qquad -\Delta^\square a=\ind_{\{0\}},\qquad
a(z)=-\frac2\pi\log|z|+k+O(|z|^{-2}),\qquad |z|\longrightarrow\infty.
\]
These are the discrete analogues of fundamental solutions of the Laplace equation. The coefficients reflect our normalization of $\Delta^\square$. Our planar $a$ is the negative of the usual nonnegative potential kernel; the asymptotics follow, with this convention, from \cite[Chapter~4]{LawlerLimic}.

Suppose $V\subseteq\Z^d$ is finite. Let $\partial V$ be the set of vertices outside $V$ having a neighbor in $V$, and let $G_V=(V\sqcup\partial V,E_V)$ be the graph whose edges join either two vertices of $V$, or a vertex of $V$ to a vertex of $\partial V$. For $x\in V$, the Green function $G_V(\cdot,x):V\sqcup\partial V\to\R$ is the unique function satisfying
\[
G_V(y,x)=0\quad(y\in\partial V),\qquad
\Delta^\square_yG_V(y,x)=-\ind_{\{y=x\}}\quad(y\in V).
\]
The argument list distinguishes the Green function $G_V(\cdot,\cdot)$ from the graph $G_V$. If $\tau_{\partial V}$ is the first hitting time of $\partial V$, then
\[
G_V(y,x)=\E^y\left[\sum_{n=0}^{\tau_{\partial V}-1}\ind_{\{S_n=x\}}\right].
\]
That is, $G_V(y,x)$ is the expected number of visits to $x$ before the walk is killed, including a possible visit at time zero. The transition matrix of the killed walk is symmetric, and consequently $G_V(x,y)=G_V(y,x)$ for $x,y\in V$.

As a function of $y$, the difference $G_V(y,x)-a(y-x)$ is harmonic on $V$. Applying optional stopping at $\tau_{\partial V}$ therefore gives
\begin{equation}\label{eq:green-potential}
G_V(y,x)=a(y-x)-\E^y a(S_{\tau_{\partial V}}-x).
\end{equation}
The following identity will allow us to measure how far a function is from being harmonic.
\begin{lemma}\label{lem:poisson}
If $V\subseteq\Z^d$ is finite and $h:V\sqcup\partial V\to\R$, then, for every $x\in V\sqcup\partial V$,
\[
h(x)=\E^x h(S_{\tau_{\partial V}})
-\sum_{z\in V}\Delta^\square h(z)G_V(x,z).
\]
The function $g(x):=\E^x h(S_{\tau_{\partial V}})$ is the unique function harmonic on $V$ that agrees with $h$ on $\partial V$.
\end{lemma}
\begin{proof}
The assertion about the harmonic extension follows from the Markov property and the maximum principle. Subtract the right-hand side of the displayed identity from $h$ and call the resulting function $u$. It vanishes on $\partial V$, and
\[
\Delta^\square u(x)=\Delta^\square h(x)
+\sum_{z\in V}\Delta^\square h(z)\Delta^\square_xG_V(x,z)
=\Delta^\square h(x)-\Delta^\square h(x)=0.
\]
The maximum principle gives $u=0$.
\end{proof}

For $x\in V$ and $I\subseteq\partial V$, the discrete harmonic measure of $I$, viewed from $x$, is
\[
\omega(x,I,G_V):=\PP^x(S_{\tau_{\partial V}}\in I).
\]
In the continuum, harmonic measure on a sufficiently smooth boundary is the outward flux of the Green function. The discrete counterpart is
\begin{equation}\label{eq:harmonic-green}
\omega(x,\{y\},G_V)=\frac1{2d}\sum_{\substack{u\in V\\u\sim y}}G_V(u,x),
\qquad y\in\partial V.
\end{equation}
Indeed, the term indexed by $u$ is the expected number of transitions from $u$ to $y$ before killing. Summing these terms counts one transition exactly when the walk exits at $y$.

We now focus on a discrete ball. For $R\geq1$ and $d\geq2$, set
\[
V_R^{(d)}:=B(0,R)\cap\Z^d,\qquad
\tau_R^{(d)}:=\tau_{\partial V_R^{(d)}},\qquad
G_R^{(d)}:=G_{V_R^{(d)}}.
\]
When the dimension is fixed we suppress the superscript on $\tau_R^{(d)}$. The potential kernel is radially symmetric up to a small error, and the exit radius satisfies $R\leq|S_{\tau_R}|<R+1$. Substituting the potential asymptotics into~\eqref{eq:green-potential} therefore gives the following estimates.
\begin{lemma}\label{lem:green-est}
For $x\in V_R^{(2)}\setminus\{0\}$,
\[
G_{V_R^{(2)}}(x,0)=\frac2\pi\log\frac R{|x|}
+O(|x|^{-2})+O(R^{-1}).
\]
For $d\geq3$ and $x\in V_R^{(d)}\setminus\{0\}$,
\[
G_{V_R^{(d)}}(x,0)=\frac{d\Gamma(d/2)}{(d-2)\pi^{d/2}}
\bigl(|x|^{2-d}-R^{2-d}\bigr)
+O_d(|x|^{-d})+O_d(R^{1-d}).
\]
\end{lemma}
\begin{proof}
In dimension two,~\eqref{eq:green-potential} gives
\[
G_{V_R^{(2)}}(x,0)=\frac2\pi\bigl(\E^x\log|S_{\tau_R}|-\log|x|\bigr)
+O(|x|^{-2})+O(R^{-2}).
\]
Since $\log|S_{\tau_R}|=\log R+O(R^{-1})$, this is the first assertion. The higher-dimensional assertion follows in the same way from
$|S_{\tau_R}|^{2-d}=R^{2-d}+O_d(R^{1-d})$.
\end{proof}
In particular, Taylor expansion of the leading terms gives
\begin{equation}\label{eq:green-boundary}
0\leq G_R^{(d)}(z,0)\leq C_d(R-|z|+1)R^{1-d},
\qquad R/2\leq|z|<R.
\end{equation}
We will also use
\begin{equation}\label{eq:green-sum}
\sum_{z\in V_R^{(d)}}G_R^{(d)}(z,0)=\E^0\tau_R\leq(R+1)^2.
\end{equation}
The equality counts all visits before exit, and the inequality follows by stopping $|S_n|^2-n$.

Using~\eqref{eq:harmonic-green} gives a more precise estimate for harmonic measure near the boundary.
\begin{lemma}\label{lem:harmonic-est}
For $y\in\partial V_R^{(d)}$,
\begin{equation}\label{eq:harmonic-expansion}
\omega(0,\{y\},G_R^{(d)})=
\frac{\Gamma(d/2)}{2\pi^{d/2}R^{d-1}}
\sum_{\substack{u\sim y\\|u|<R}}\E^u\bigl[|S_{\tau_R}|-|u|\bigr]
+O_d(R^{-d}).
\end{equation}
\end{lemma}
\begin{proof}
Every neighbor $u$ in the sum satisfies $R-1\leq|u|<R$. By~\eqref{eq:green-potential} and~\eqref{eq:harmonic-green}, the left-hand side equals
\[
\frac1{2d}\sum_{\substack{u\sim y\\|u|<R}}
\bigl(a(u)-\E^u a(S_{\tau_R})\bigr).
\]
In dimension two, expand $\log r$ at $R$ for $r\in[R-1,R+1]$:
\[
\log r=\log R+\frac{r-R}{R}+O(R^{-2}).
\]
Using the coefficient $-2/\pi$ in $a$ gives the asserted coefficient $1/(2\pi R)$. In dimensions $d\geq3$, use instead
\[
r^{2-d}=R^{2-d}+(2-d)R^{1-d}(r-R)+O_d(R^{-d}).
\]
Multiplication by the potential coefficient and the factor $1/(2d)$ gives
$\Gamma(d/2)/(2\pi^{d/2}R^{d-1})$, as required. These expansions prove the estimate for large $R$; increasing the error constant covers bounded $R$.
\end{proof}
\begin{corollary}\label{cor:atom-upper}
For $d\geq2$ there is a constant $C_d$ such that, for all $R\geq1$ and $y\in\partial V_R^{(d)}$,
\[
\omega(0,\{y\},G_R^{(d)})\leq C_dR^{1-d}.
\]
\end{corollary}
\begin{proof}
There are at most $2d$ terms in~\eqref{eq:harmonic-expansion}, and each expectation lies between $0$ and $2$.
\end{proof}
In fact, there is also a uniform lower bound. The following statement is a special case of \cite[Lemma~6.3.7]{LawlerLimic}; we include a proof from the estimates above.
\begin{lemma}\label{lem:atom-two-sided}
For $d\geq2$ there are constants $0<c_d<C_d$ such that, for all $R\geq1$ and $y\in\partial V_R^{(d)}$,
\[
c_dR^{1-d}\leq\omega(0,\{y\},G_R^{(d)})\leq C_dR^{1-d}.
\]
\end{lemma}
\begin{proof}
Only the lower bound remains to be proved. Fix a neighbor $u\in V_R^{(d)}$ of $y$. Choose a constant $L=L(d)$ large enough that the leading term in Lemma~\ref{lem:green-est}, at a point of depth between $L$ and $L+1$ inside the sphere, dominates its error term. Thus, for all sufficiently large $R$,
\[
G_R^{(d)}(v,0)\geq c_dR^{1-d}
\quad\text{whenever}\quad L\leq R-|v|\leq L+1.
\]
To reach such a point from $u$, repeatedly move one step toward zero in a coordinate of maximal absolute value. While the radius is at least $R/2$, each step decreases it by at least $1/(3\sqrt d)$, provided $R$ is large enough. Consequently, after at most $K_d$ steps, where $K_d$ is independent of $R$, we reach an appropriate $v$. All these steps remain inside the ball. The probability of following this prescribed path is at least $(2d)^{-K_d}$, so the Markov property gives
\[
G_R^{(d)}(u,0)\geq(2d)^{-K_d}G_R^{(d)}(v,0)\geq c_dR^{1-d}.
\]
Apply~\eqref{eq:harmonic-green} to conclude. In a bounded range of radii there are only finitely many distinct lattice balls, and every outer boundary vertex has positive harmonic measure. Decreasing $c_d$ covers these remaining cases.
\end{proof}

We finish with an estimate for escaping a ball before leaving a half-space. The extra $1$ accounts for the lattice mesh; it is necessary when the starting point is arbitrarily close to a hyperplane. See also \cite[Exercise~7.5]{LawlerLimic}.
\begin{lemma}\label{lem:half-space}
For a unit vector $v\in\R^d$ and $\alpha\in\R$, let
\[
H_{v,\alpha}:=\{z\in\R^d:\langle z,v\rangle>\alpha\},
\]
and let $\pi_{H_{v,\alpha}}$ be orthogonal projection onto its boundary hyperplane. There is a constant $C_d$ such that, for $x\in H_{v,\alpha}\cap\Z^d$ and $R\geq1$,
\[
\PP^x\!\left(\tau_{B(\pi_{H_{v,\alpha}}(x),R)}<\tau_{H_{v,\alpha}}\right)
\leq C_d\frac{|x-\pi_{H_{v,\alpha}}(x)|+1}{R}.
\]
\end{lemma}
\begin{proof}
Translate the projection point to zero, and write $a=|x-\pi_{H_{v,\alpha}}(x)|$. The starting point is now $av$ and the half-space is $H=\{z:\langle z,v\rangle>0\}$. It suffices to consider $0<a<R$ and $R\geq4$; the remaining cases follow by increasing $C_d$.

The idea is to find a positive superharmonic function which is small near the flat boundary and bounded below on the spherical boundary. Define
\[
\phi(z):=
\begin{cases}
\log\bigl(|z+Rv|/R\bigr),&d=2,\\
1-\bigl(R/|z+Rv|\bigr)^{d-2},&d\geq3.
\end{cases}
\]
This function is harmonic in the continuum on a neighborhood of $B(0,R)\cap H$. Its fourth derivatives on the one-neighborhood of this set are bounded by $C_dR^{-4}$, since its singularity at $-Rv$ is at distance at least $R-1$. Pairing opposite lattice increments in a fourth-order Taylor expansion therefore gives
$|\Delta^\square\phi|\leq C_dR^{-4}$ in $B(0,R)\cap H$. As $\Delta^\square|z|^2=1$, the function
\[
h(z):=\phi(z)+\frac{A_d}{R}
+\frac{A_d}{R^4}\bigl((R+1)^2-|z|^2\bigr)
\]
is superharmonic there when $A_d$ is sufficiently large.

At every possible exit vertex from $B(0,R)\cap H$, one has $|z|\leq R+1$ and $\langle z,v\rangle\geq-1$. Hence $|z+Rv|\geq R-1$, and the added constant makes $h$ nonnegative. If the walk exits the ball before leaving $H$, then $|z|\geq R$ and $\langle z,v\rangle>0$, so $|z+Rv|\geq\sqrt2R$ and $h(z)\geq c_d>0$. Finally,
\[
h(av)\leq C_d\frac aR+\frac{C_d}{R}+\frac{C_d}{R^2}
\leq C_d\frac{a+1}{R}.
\]
Optional stopping at the exit time from $B(0,R)\cap H$ proves the result.
\end{proof}

\begin{lemma}\label{lem:uniform-quantization}
For every $d\geq2$ there is a constant $c_d>0$ such that
$W_1(\mu_R^{(d)},\nu_R^{(d)})\geq c_d$ for all $R\geq1$.
\end{lemma}
\begin{proof}
The set $\partial V_R^{(d)}$ has at most $C_dR^{d-1}$ points. This follows by putting disjoint unit cubes around its points: their union is contained in an annulus of fixed dimensional width around the sphere. For $0<\eta\leq1$, any Euclidean ball of radius $\eta$ has $\nu_R^{(d)}$-mass at most $C_d(\eta/R)^{d-1}$. Consequently the union of the $\eta$-balls around all points of $\partial V_R^{(d)}$ has $\nu_R^{(d)}$-mass at most $C_d\eta^{d-1}$. Choose $\eta=\eta_d>0$ so this is at most $1/2$. In every coupling, at least half the continuous mass lies at distance at least $\eta_d$ from the support of the discrete measure. Thus $W_1\geq\eta_d/2$.
\end{proof}

\section{Bounds in dimension 2}\label{sec:planar}
Since we have fixed $d=2$, throughout this section let $\mu_R:=\mu_R^{(2)}$, $\nu_R:=\nu_R^{(2)}$, $V_R:=V_R^{(2)}$, $G_R:=G_R^{(2)}$, and $\tau_R:=\tau_R^{(2)}$. Constants in this section are absolute. We first prove the estimates for sufficiently large $R$. The bounded range of radii will be dealt with at the end.

\subsection{\texorpdfstring{Upper bound for $W_p(\mu_R,\nu_R)$ when $d=2$}{Upper bound in dimension 2}}
To get an upper bound, the first step is to smooth out our discrete harmonic measure and then project it onto the boundary of $B(0,R)$. Let $X\sim\mu_R$, let $U$ be independent of $X$ and uniform on $B(0,1)$, and set
\[
 Z:=X+U,\qquad \widehat Z:=R\frac{X+U}{|X+U|}.
\]
Write $\eta_R$ for the law of $Z$ and $\widehat\eta_R$ for the law of $\widehat Z$. The event $X+U=0$ has probability zero and therefore does not affect this definition. Since $R\leq |X|<R+1$, we have $|\widehat Z-X|\leq3$, and hence
\begin{equation}\label{eq:planar-smoothing-cost}
 W_p(\mu_R,\nu_R)\leq 3+W_p(\widehat\eta_R,\nu_R).
\end{equation}

Parametrize the circle by $Re^{i\theta}$, $0\leq\theta<2\pi$, and write $\widehat\eta_R(d\theta)=\rho_R(\theta)\,d\theta$. We will only need the upper bound
\begin{equation}\label{eq:planar-density-upper}
 0\leq\rho_R(\theta)\leq C.
\end{equation}
Indeed, Corollary~\ref{cor:atom-upper} bounds each atom of $\mu_R$ by $C/R$, and a point of the plane belongs to at most a fixed number of unit disks centered at lattice points. Thus the density of $\eta_R$ is at most $C/R$. Its support is contained in $\{R-1\leq |z|\leq R+2\}$. Integrating this density along a ray, with the polar-coordinate Jacobian $r\,dr$, proves \eqref{eq:planar-density-upper}.

The useful feature of dimension two is that the boundary is a circle. We can construct a coupling by comparing cumulative distribution functions. For a probability measure $\sigma$ on the circle, write
\[
 F_\sigma(Re^{i\theta})=\sigma(\{Re^{it}:0\leq t\leq\theta\}),\qquad
 \widehat F_R(\theta):=F_{\widehat\eta_R}(Re^{i\theta}).
\]
For completeness, the corresponding generalized inverse is
\[
 F_\sigma^{-1}(s):=R e^{i\inf\{\theta\in[0,2\pi):F_\sigma(Re^{i\theta})>s\}},\qquad 0\leq s<1.
\]
If $U$ is uniform on $[0,1]$, then $F_\sigma^{-1}(U)$ has law $\sigma$. Since $\widehat\eta_R$ has no atoms, $\widehat F_R(\arg X)$ is uniform on $[0,1]$ when $X\sim\widehat\eta_R$. Consequently
\[
 \bigl(X,R e^{2\pi i F_{\widehat\eta_R}(X)}\bigr)
\]
is a coupling of $\widehat\eta_R$ and $\nu_R$. We use this coupling only to obtain an upper bound; no optimality assertion on the circle is needed. The inequality $|e^{it}-e^{is}|\leq |t-s|$, followed by \eqref{eq:planar-density-upper}, gives
\begin{equation}\label{eq:planar-cdf-transport}
 W_p(\widehat\eta_R,\nu_R)
 \leq C R\left(\int_0^{2\pi}\left|\widehat F_R(\theta)-\frac{\theta}{2\pi}\right|^p\,d\theta\right)^{1/p}.
\end{equation}
The constant is uniform for $1\leq p<\infty$.

Our next goal is therefore to estimate this difference of cumulative distribution functions. The connection with potential theory is provided by the Hilbert transform. For a signed measure $\sigma$ in the plane, its logarithmic potential is
\[
 U^\sigma(y):=\int \log|y-z|\,d\sigma(z),
\]
whenever the integral is defined. Lemma~\ref{lem:hilbert-cdf} shows that the primitive of a zero-mass measure on the circle is, up to an additive constant, the Hilbert transform of its logarithmic potential. We will prove that the potential of $\widehat\eta_R-\nu_R$ is bounded by $C/R$ on the circle. The Hilbert transform maps bounded functions into BMO~\cite[Chapter VI, Corollaries 2.3 and 2.5]{Garnett}, and the John--Nirenberg inequality will then give the required moment estimates.

\begin{lemma}\label{lem:planar-unprojected-potential}
For $R\geq4$,
\[
 \sup_{|y|=R}|U^{\eta_R}(y)-U^{\nu_R}(y)|\leq \frac{C}{R}.
\]
\end{lemma}
\begin{proof}
The logarithmic potential of the uniform measure on the circle equals $\log R$ on the closed disk. To estimate the other potential, put
\[
 \Psi(w):=\mathbb E\log|w-U|
 =\begin{cases}
 (|w|^2-1)/2,& |w|\leq1,\\
 \log|w|,& |w|\geq1,
 \end{cases}
 \qquad \Psi_y(z):=\Psi(y-z).
\]
The displayed formula follows by integration in polar coordinates. Since $Z=S_{\tau_R}+U$, we have $U^{\eta_R}(y)=\mathbb E^0\Psi_y(S_{\tau_R})$. The discrete Green representation therefore gives
\begin{equation}\label{eq:planar-green-potential}
 U^{\eta_R}(y)-\log R
 =\sum_{z\in V_R}\Delta^\square\Psi_y(z)G_R(z,0),\qquad |y|=R.
\end{equation}
Here $\Psi_y(0)=\log R$.

There is an absolute constant such that
\begin{equation}\label{eq:planar-consistency}
 |\Delta^\square\Psi_y(z)|\leq C(1+|z-y|)^{-4}.
\end{equation}
For $|z-y|\leq2$ this follows from the explicit formula for $\Psi$. Outside this region, expand $\log|y-z|$ along each coordinate direction through third order, with a fourth-order remainder. Symmetry cancels the odd terms, and the second-order terms sum to zero because the logarithm is harmonic there. Its fourth derivatives are bounded by $C|z-y|^{-4}$.

When $|z-y|\leq R/2$, we have $|z|\geq R/2$. The potential-kernel estimate in Lemma~\ref{lem:green-est} implies
\[
 0\leq G_R(z,0)\leq C\frac{R-|z|+1}{R}
 \leq C\frac{1+|z-y|}{R}.
\]
Consequently, the part of \eqref{eq:planar-green-potential} in this region is bounded in absolute value by
\[
 \frac{C}{R}\sum_{z\in\mathbb Z^2}(1+|z-y|)^{-3}\leq\frac{C}{R}.
\]
The sum is uniformly finite: the number of lattice points with $j\leq |z-y|<j+1$ is at most $C(j+1)$.
For the remaining points, \eqref{eq:planar-consistency} is at most $CR^{-4}$, while
\[
 \sum_{z\in V_R}G_R(z,0)=\mathbb E^0\tau_R\leq(R+1)^2.
\]
The last inequality follows by stopping the martingale $|S_n|^2-n$. This remaining contribution is at most $CR^{-2}$, proving the lemma.
\end{proof}

\begin{lemma}\label{lem:planar-projection-potential}
For $R\geq4$,
\[
 \sup_{|y|=R}|U^{\widehat\eta_R}(y)-U^{\eta_R}(y)|\leq\frac{C}{R}.
\]
\end{lemma}
\begin{proof}
Write $r=|Z|$ and let $\alpha\in[-\pi,\pi]$ be the angle between $Z$ and $y$. The exact identity
\[
 |y-Z|^2=(r-R)^2+\frac rR|y-\widehat Z|^2
\]
accounts for both possibilities $r<R$ and $r\geq R$. Since $|r-R|\leq2$ and $r/R$ is bounded away from zero, it gives
\[
 \left|\log\frac{|y-Z|}{|y-\widehat Z|}\right|
 \leq \frac{C}{R}+\frac12\log\left(1+\frac{C}{|y-\widehat Z|^2}\right).
\]
Also $|y-\widehat Z|=2R|\sin(\alpha/2)|\geq (2/\pi)R|\alpha|$.
The angular density of $\widehat Z$ is bounded by \eqref{eq:planar-density-upper}. It follows that
\[
 \mathbb E\left|\log\frac{|y-Z|}{|y-\widehat Z|}\right|
 \leq \frac{C}{R}+C\int_0^\pi\log\left(1+\frac{C}{R^2\alpha^2}\right)\,d\alpha
 \leq \frac{C}{R}.
\]
For the last inequality, set $t=R\alpha$ and use the integrability of $\log(1+C/t^2)$ on $(0,\infty)$. This also justifies the integrability of the logarithms used in the argument.
\end{proof}

Combining the two lemmas gives the potential estimate needed below.
\begin{lemma}\label{lem:planar-potential-small}
For $R\geq4$,
\begin{equation}\label{eq:planar-potential-small}
 \|U^{\widehat\eta_R-\nu_R}\|_{L^\infty(\partial B(0,R))}\leq C/R.
\end{equation}
\end{lemma}
To apply Lemma~\ref{lem:hilbert-cdf}, identify the circle with $\mathbb T$ using the angular parametrization. The factor $\log R$ introduced by this rescaling disappears because $\widehat\eta_R-\nu_R$ has total mass zero. Both measures are invariant under reflection in the real axis. Since they have no atoms, this symmetry implies
\[
 \left(\widehat F_R(2\pi-\theta)-\frac{2\pi-\theta}{2\pi}\right)
 =-\left(\widehat F_R(\theta)-\frac\theta{2\pi}\right).
\]
Thus the difference of cumulative distribution functions has mean zero. The additive constant in Lemma~\ref{lem:hilbert-cdf} is therefore zero, and
\[
 \widehat F_R(\theta)-\frac\theta{2\pi}
 =-\frac1\pi H(U^{\widehat\eta_R-\nu_R})(\theta).
\]

Recall that the BMO seminorm is
\[
 \|f\|_{\mathrm{BMO}(\mathbb T)}
 :=\sup_{I\subseteq\mathbb T}\frac1{|I|}\int_I|f-f_I|\,d\theta,
 \qquad f_I:=\frac1{|I|}\int_I f\,d\theta,
\]
where the supremum is over arcs. Boundedness of the Hilbert transform from $L^\infty$ to BMO and \eqref{eq:planar-potential-small} imply
\[
 \left\|\widehat F_R-\frac\theta{2\pi}\right\|_{\mathrm{BMO}(\mathbb T)}\leq C/R.
\]
The John--Nirenberg inequality~\cite{JN}, applied with the mean-zero normalization just verified, now gives
\[
 \left|\left\{\theta:\left|\widehat F_R(\theta)-\frac\theta{2\pi}\right|>t\right\}\right|
 \leq C e^{-cRt},\qquad t\geq0.
\]
Integrating this tail estimate yields, for every $1\leq p<\infty$,
\begin{equation}\label{eq:planar-cdf-moments}
 \left\|\widehat F_R-\frac\theta{2\pi}\right\|_{L^p(\mathbb T)}
 \leq \frac{C}{R}\Gamma(p+1)^{1/p}\leq \frac{Cp}{R}.
\end{equation}
By \eqref{eq:planar-cdf-transport}, this proves $W_p(\widehat\eta_R,\nu_R)\leq Cp$.

We also need a bound that remains useful as $p$ tends to infinity. The density bound \eqref{eq:planar-density-upper} shows that $\widehat F_R(\theta)-\theta/(2\pi)$ is Lipschitz, with an absolute Lipschitz constant. For any $\theta_0$, average over an interval $I$ of length $1/R$ containing $\theta_0$. H\"older's inequality and \eqref{eq:planar-cdf-moments} give
\[
 \left|\widehat F_R(\theta_0)-\frac{\theta_0}{2\pi}\right|
 \leq\frac{C}{R}+R^{1/q}\left\|\widehat F_R-\frac\theta{2\pi}\right\|_{L^q(\mathbb T)}
 \leq\frac{C}{R}+\frac{CqR^{1/q}}R.
\]
Take $q=\max\{2,\log R\}$. Then $R^{1/q}$ is bounded, so the same coupling gives
\[
 W_\infty(\widehat\eta_R,\nu_R)\leq C(1+\log R).
\]
Together with \eqref{eq:planar-smoothing-cost}, monotonicity in $p$, and the trivial diameter bound for $1\leq R\leq4$, we conclude that
\[
 W_p(\mu_R,\nu_R)\leq C\min\{p,1+\log R\},\qquad 1\leq p\leq\infty.
\]

\subsection{\texorpdfstring{Lower bound for $W_p(\mu_R,\nu_R)$ when $d=2$}{Lower bound in dimension 2}}
Let $\widehat\mu_R$ be the radial projection of $\mu_R$ onto $\partial B(0,R)$. Since projection onto the closed ball is $1$-Lipschitz and fixes $\nu_R$,
\[
 W_p(\widehat\mu_R,\nu_R)\leq W_p(\mu_R,\nu_R).
\]
We will find disjoint arcs on which $\widehat\mu_R$ has less mass than $\nu_R$. Any coupling must bring the missing mass into these arcs. The following lemma explains how this forces a transport cost.

\begin{lemma}\label{lem:arc-deficit-transport}
Suppose $I_1,\ldots,I_m$ are disjoint arcs of $\partial B(0,R)$ and
\[
 \nu_R(I_i)-\widehat\mu_R(I_i)\geq\delta_i>0.
\]
Then, for $1\leq p<\infty$,
\[
 W_p(\widehat\mu_R,\nu_R)\geq cR\left(\sum_{i=1}^m\delta_i^{p+1}\right)^{1/p},
\]
where $c>0$ is absolute and independent of $p$.
\end{lemma}
\begin{proof}
Fix a coupling $(X,Y)$, with $X\sim\widehat\mu_R$ and $Y\sim\nu_R$. At least $\delta_i$ of its mass satisfies $X\notin I_i$ and $Y\in I_i$. The subset of $I_i$ at Euclidean distance less than $t$ from its complement has arclength at most $Ct$, and hence $\nu_R$-mass at most $Ct/R$. This follows from the comparison between chord distance and the shorter arclength on a circle.
Choose $t=cR\delta_i$, with $c$ small enough that this boundary strip has mass at most $\delta_i/2$. At least $\delta_i/2$ of the incoming mass must then travel distance at least $cR\delta_i$. Since the events in question have $Y$ in disjoint arcs, their costs can be added:
\[
 \mathbb E|X-Y|^p\geq\frac{c^pR^p}{2}\sum_i\delta_i^{p+1}.
\]
Taking the infimum and the $p$th root proves the result, with a constant independent of $p$. Notice that this argument uses only the uniform density of the target measure $\nu_R$; it does not require a density for $\widehat\mu_R$.
\end{proof}

We now construct the arcs. The mechanism is the one suggested by the staircase shape of the lattice boundary: near the upper end of a vertical boundary segment, the next segment is recessed by one lattice unit and screens part of the harmonic measure.
Let $\varepsilon>0$ be an absolute constant to be chosen sufficiently small. For sufficiently large $R$ and integers $1\leq k\leq\lfloor\varepsilon R\rfloor+1$, define
\[
 m_k:=\max\{j\in\mathbb Z_{\geq1}:(\lfloor R\rfloor-k)^2+j^2<R^2\},\qquad
 m_0=0,\qquad l_k:=m_k-m_{k-1}.
\]
The sets defining these maxima are nonempty in the stated range once $R$ is sufficiently large. We select terraces only for $2\leq k\leq\lfloor\varepsilon R\rfloor$; the extra height at $\lfloor\varepsilon R\rfloor+1$ describes the adjacent recessed terrace. In particular, the convention $m_0=0$ has no effect on the argument. Subtracting the two square roots that determine consecutive heights shows that, uniformly for the selected indices,
\begin{equation}\label{eq:staircase-lengths}
 l_k\asymp \sqrt{R/k},\qquad l_{k+1}\asymp l_k.
\end{equation}
For completeness, for $k\geq2$ the difference before rounding is
\[
 \frac{2\lfloor R\rfloor-2k+1}
 {\sqrt{R^2-(\lfloor R\rfloor-k)^2}
 +\sqrt{R^2-(\lfloor R\rfloor-k+1)^2}}
 \asymp\sqrt{R/k}.
\]
Rounding changes the difference by at most two. Choosing $\varepsilon$ small makes this error harmless.

We will use only a short window near the upper end of each terrace. The choice of its width balances two errors. In a window of width $A$, curvature contributes an error of order $A/l_k$ per vertex, while failure of localization contributes an error of order $1/A$. After summing over the window, these errors have order $A^2/l_k+1$, apart from the common factor $R^{-1}$ in harmonic measure. In contrast, the screening contribution will sum like $\sum_{s=0}^{\lfloor A\rfloor}(s+1)^{-1}$, giving a gain of order $\log A$. Taking $A$ comparable to $\sqrt{l_k}$ keeps the errors bounded while retaining a gain of order $\log l_k$.

Accordingly, put $m'_k:=\lfloor\sqrt{l_k}\rfloor$. The boundary edges along the full terrace are $(x_{k,s},y_{k,s})$, where
\[
 x_{k,s}:=(\lfloor R\rfloor-k,m_k-s),\qquad
 y_{k,s}:=(\lfloor R\rfloor-k+1,m_k-s),
 \qquad s\in\{0,1,\ldots,l_k-1\}.
\]
Here $x_{k,s}\in V_R$ and $y_{k,s}\in\partial V_R$. We select only $0\leq s\leq m'_k$ and put $I_k=\{y_{k,0},\ldots,y_{k,m'_k}\}$. For these selected indices, $y_{k,s}$ has exactly one neighbor in $V_R$, namely $x_{k,s}$, provided $\varepsilon$ is sufficiently small. The corresponding continuous arc is
\[
 \widetilde I_k:=\{Re^{i\theta}:\arg(y_{k,m'_k})\leq\theta\leq\arg(y_{k,0})\}.
\]
All the arguments here lie in the first quadrant. These arcs are disjoint.
Moreover,
\begin{equation}\label{eq:staircase-projection-exact}
 \widehat\mu_R(\widetilde I_k)=\sum_{s=0}^{m'_k}\mu_R(\{y_{k,s}\}).
\end{equation}
Here is a useful way to check that no other exit vertices project onto the arc. Write $a=\lfloor R\rfloor-k$. Every point on this arc has first coordinate in $(a,a+1]$. Every exit vertex $w$ has $R\leq|w|<R+1$, so if its projection lies on the arc, then
\[
 a<w_1<(a+1)(1+1/R)<a+2.
\]
Its integer first coordinate is therefore $a+1$. Monotonicity of the argument along this vertical line now gives precisely the vertices listed in $I_k$.

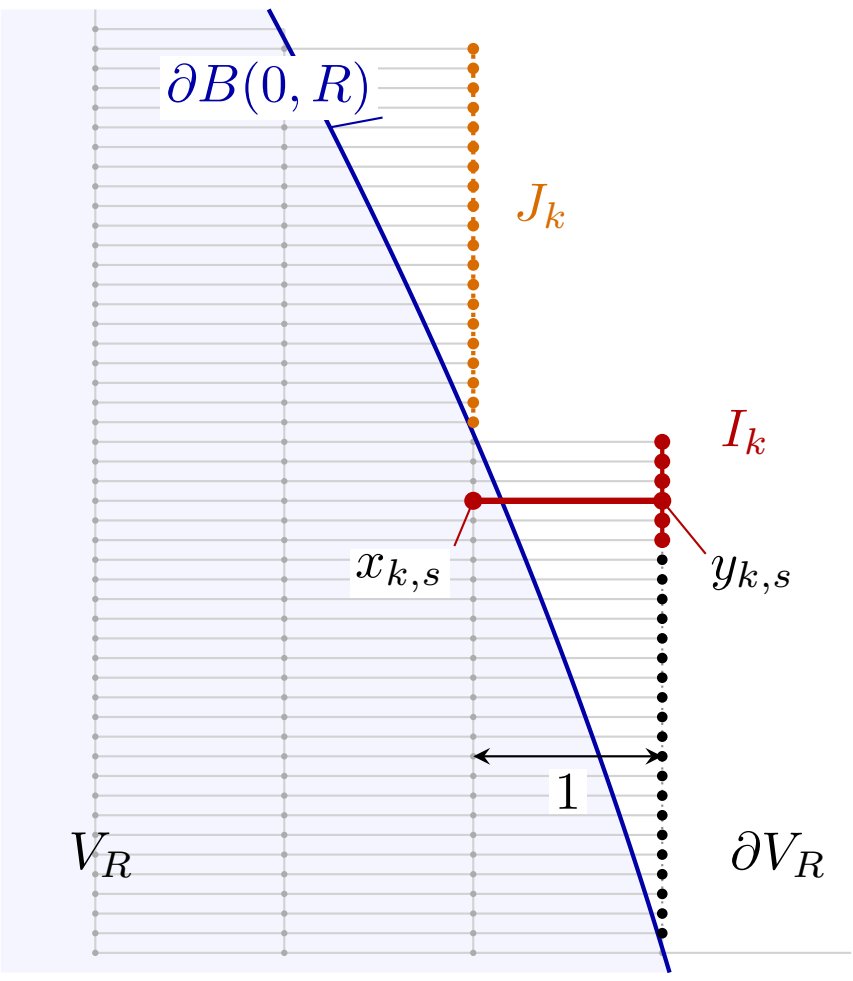
\begin{figure}[!hb]
\centering
\begin{tikzpicture}[x=1.25cm,y=0.13cm,>=stealth,font=\small]
  \def\circlecoords{(1.0387690,-27.000)
      (1.0231990,-26.500)
      (1.0075037,-26.000)
      (0.9916833,-25.500)
      (0.9757377,-25.000)
      (0.9596669,-24.500)
      (0.9434709,-24.000)
      (0.9271497,-23.500)
      (0.9107034,-23.000)
      (0.8941318,-22.500)
      (0.8774350,-22.000)
      (0.8606129,-21.500)
      (0.8436657,-21.000)
      (0.8265933,-20.500)
      (0.8093956,-20.000)
      (0.7920727,-19.500)
      (0.7746246,-19.000)
      (0.7570513,-18.500)
      (0.7393527,-18.000)
      (0.7215289,-17.500)
      (0.7035798,-17.000)
      (0.6855055,-16.500)
      (0.6673060,-16.000)
      (0.6489812,-15.500)
      (0.6305311,-15.000)
      (0.6119558,-14.500)
      (0.5932553,-14.000)
      (0.5744294,-13.500)
      (0.5554783,-13.000)
      (0.5364020,-12.500)
      (0.5172003,-12.000)
      (0.4978734,-11.500)
      (0.4784212,-11.000)
      (0.4588437,-10.500)
      (0.4391409,-10.000)
      (0.4193129,-9.500)
      (0.3993595,-9.000)
      (0.3792808,-8.500)
      (0.3590768,-8.000)
      (0.3387476,-7.500)
      (0.3182930,-7.000)
      (0.2977131,-6.500)
      (0.2770078,-6.000)
      (0.2561773,-5.500)
      (0.2352214,-5.000)
      (0.2141402,-4.500)
      (0.1929336,-4.000)
      (0.1716017,-3.500)
      (0.1501445,-3.000)
      (0.1285619,-2.500)
      (0.1068540,-2.000)
      (0.0850207,-1.500)
      (0.0630621,-1.000)
      (0.0409781,-0.500)
      (0.0187687,0.000)
      (-0.0035661,0.500)
      (-0.0260262,1.000)
      (-0.0486117,1.500)
      (-0.0713226,2.000)
      (-0.0941589,2.500)
      (-0.1171205,3.000)
      (-0.1402076,3.500)
      (-0.1634201,4.000)
      (-0.1867580,4.500)
      (-0.2102213,5.000)
      (-0.2338100,5.500)
      (-0.2575241,6.000)
      (-0.2813637,6.500)
      (-0.3053286,7.000)
      (-0.3294190,7.500)
      (-0.3536349,8.000)
      (-0.3779762,8.500)
      (-0.4024429,9.000)
      (-0.4270351,9.500)
      (-0.4517528,10.000)
      (-0.4765959,10.500)
      (-0.5015645,11.000)
      (-0.5266585,11.500)
      (-0.5518780,12.000)
      (-0.5772230,12.500)
      (-0.6026935,13.000)
      (-0.6282895,13.500)
      (-0.6540109,14.000)
      (-0.6798579,14.500)
      (-0.7058304,15.000)
      (-0.7319284,15.500)
      (-0.7581519,16.000)
      (-0.7845009,16.500)
      (-0.8109754,17.000)
      (-0.8375755,17.500)
      (-0.8643011,18.000)
      (-0.8911522,18.500)
      (-0.9181289,19.000)
      (-0.9452311,19.500)
      (-0.9724589,20.000)
      (-0.9998122,20.500)
      (-1.0272911,21.000)
      (-1.0548956,21.500)
      (-1.0826256,22.000)}
  \clip (-3.15,-28) rectangle (3.2,23);
  \fill[blue!4] (-2.5,-27)
    -- plot coordinates {\circlecoords}
    -- (-2.5,22) -- cycle;
  \foreach \j in {-26,...,21}{
    \foreach \i in {-2,...,1}{
      \pgfmathtruncatemacro{\inside}{7996-3996*\i-\i^2-(89+\j)^2 > 0}
      \ifnum\inside=1
        \draw[gray!35,thin] (\i,\j)--(\i+1,\j);
          \draw[gray!35,thin] (\i,\j)--(\i,\j+1);
        \fill[gray!65] (\i,\j) circle[radius=0.6pt];
      \fi
    }
  }
  \draw[blue!65!black,thick]
    plot coordinates {\circlecoords};
  \draw[black!45,densely dotted] (1,-25)--(1,0);
  \draw[orange!85!black,thick,densely dotted] (0,1)--(0,20);
  \foreach \j in {-25,...,0}{\fill[black] (1,\j) circle[radius=1.0pt];}
  \foreach \j in {1,...,20}{\fill[orange!85!black] (0,\j) circle[radius=1.1pt];}
  \draw[red!70!black,thick] (1,-5)--(1,0);
  \foreach \j in {-5,...,0}{\fill[red!70!black] (1,\j) circle[radius=1.5pt];}
  \draw[red!70!black,very thick] (0,-3)--(1,-3);
  \fill[red!70!black] (0,-3) circle[radius=1.7pt];
  \fill[red!70!black] (1,-3) circle[radius=1.7pt];
  \node[anchor=east,fill=white,inner sep=1pt] at (-0.12,-6.7) {$x_{k,s}$};
  \draw[red!70!black,thin] (-0.1,-5.3)--(0,-3);
  \node[anchor=west,fill=white,inner sep=1pt] at (1.22,-6.8) {$y_{k,s}$};
  \draw[red!70!black,thin] (1.23,-5.7)--(1,-3);
  \node[red!70!black,anchor=west] at (1.2,0.5) {$I_k$};
  \node[orange!85!black,anchor=west,fill=white,inner sep=1pt] at (0.18,12) {$J_k$};
  \node[blue!65!black,anchor=east,fill=white,inner sep=1pt] at (-0.5,18) {$\partial B(0,R)$};
  \draw[blue!65!black,thin] (-0.48,16.5)--(-0.7581519,16);
  \node[anchor=west] at (-2.25,-21) {$V_R$};
  \node[anchor=west] at (1.25,-21) {$\partial V_R$};
  \draw[<->,thin] (0,-16)--(1,-16);
  \node[fill=white,inner sep=1pt] at (0.5,-17.8) {$1$};
\end{tikzpicture}
\caption{The upper end of a vertical terrace of the discrete ball. The red set $I_k$ lies one lattice unit to the right of the orange, recessed terrace $J_k$. A walk started at $x_{k,s}$ can be absorbed at $J_k$ before reaching the line through $I_k$; this reduces the mass assigned to $I_k$. The vertices and circle shown are those of the exact ball with $R=2000$ and $k=2$; horizontal distances are enlarged relative to vertical distances to make the unit step visible. Dotted lines connect boundary vertices only as a visual guide.}
\label{fig:staircase}
\end{figure}

The boundary edges along the adjacent recessed terrace are $(u_{k,s},z_{k,s})$, where
\[
 u_{k,s}:=(\lfloor R\rfloor-k-1,m_k+s),\qquad
 z_{k,s}:=(\lfloor R\rfloor-k,m_k+s),
 \qquad s\in\{1,\ldots,l_{k+1}\}.
\]
Thus $u_{k,s}\in V_R$, $z_{k,s}\in\partial V_R$, and the recessed terrace is $J_k:=\{z_{k,1},\ldots,z_{k,l_{k+1}}\}$.
Figure~\ref{fig:staircase} illustrates the two terraces and the screening mechanism.

\begin{lemma}\label{lem:planar-staircase-deficit}
There are absolute constants $\varepsilon,c>0$ such that, for all sufficiently large $R$ and every $2\leq k\leq\lfloor\varepsilon R\rfloor$,
\[
 \nu_R(\widetilde I_k)-\widehat\mu_R(\widetilde I_k)
 \geq\frac{c}{R}\log(R/k).
\]
\end{lemma}
\begin{proof}
Fix $k$ and abbreviate $a=\lfloor R\rfloor-k$, $m=m_k$, $A=m'_k$, and $l=l_k$ inside this proof. We retain the factor $a/R$ in the estimates: it is the normal component of the relevant lattice edge, and it is also the factor appearing in the arclength of the projected segment.

For each integer $0\leq s\leq A$, direct subtraction of squares gives
\[
 0<R-|x_{k,s}|\leq C\frac{s+1}{l}\leq\frac{C}{A}.
\]
Indeed, $m<\sqrt{R^2-a^2}\leq m+1$, and $\sqrt{R^2-a^2}/R\asymp1/l$ by \eqref{eq:staircase-lengths}.
After decreasing $\varepsilon$ and then increasing the fixed lower threshold for $R$, we may assume
\[
 \min\{l_k,l_{k+1}\}\geq20A+4,\qquad a,m\geq8A+4.
\]
In the ball $B((a,m),4A+1)$, the lattice boundary therefore consists of just two faces:
\[
 (a+1,m-r)\quad(r\in\mathbb Z_{\geq0}),\qquad
 (a,m+r)\quad(r\in\mathbb Z_{\geq1}).
\]
To verify this description, use $m-4A-2>m_{k-1}$ and $m+4A+2<m_{k+1}$. In this neighborhood, including the neighbors of its vertices, points whose first coordinate is at least $a+1$ are outside the disk, and those whose first coordinate is at most $a-1$ are inside. The coordinates are positive here, so this follows directly by comparing with the two adjacent columns. On the column with first coordinate $a$, the last interior height is exactly $m$. These facts give the two faces displayed above. On the first face the exit overshoot $|w|-R$ equals $a/R+O(1/A)$; on the second it is $O(1/A)$. These estimates follow by subtracting squares, uniformly in the larger ball: a vertical displacement of at most $4A+1$ changes the radius by $O(A/l)=O(1/A)$, and the horizontal unit step contributes $a/R+O(R^{-1})$.

Start the walk at $x_{k,s}$. Let $\widetilde\tau_{R,k}$ be its first visit to the vertical line $\{x_1=a+1\}$, and let $T$ be its first exit time from $B((a,m),4A)$. The starting distance from the line is one, and leaving this smaller ball requires a displacement of at least $3A$ from $x_{k,s}$. The escape estimate in Lemma~\ref{lem:axis-halfspace} therefore gives
\[
 \mathbb P^{x_{k,s}}(T\leq\widetilde\tau_{R,k})\leq C/A.
\]
The weak inequality includes a jump that leaves the auxiliary ball and hits the line simultaneously. Also, $\{\tau_R\geq T\}\subseteq\{T\leq\widetilde\tau_{R,k}\}$: if the line were reached before $T$, its hitting point would already be outside the disk, by the local description above.

The half-plane tail estimate in the same lemma gives
\[
 \mathbb P^{x_{k,s}}(S_{\widetilde\tau_{R,k},2}\geq m+1)\geq\frac{c}{s+1}.
\]
On this event, the vertex immediately before the first hit of the line has first coordinate $a$ and height at least $m+1$, so it already lies outside the disk. If additionally $T>\widetilde\tau_{R,k}$, the walk must therefore have exited before $\widetilde\tau_{R,k}$, through the recessed face. In particular,
\[
 \mathbb P^{x_{k,s}}\bigl(\tau_R<T,\ (S_{\tau_R})_1=a\bigr)
 \geq\frac{c}{s+1}-\frac{C}{A}.
\]
All other exits before $T$ lie on the protruding face, while exits at or after $T$ have probability at most $C/A$. Since every exit overshoot lies in $[0,1]$, the two local overshoot estimates now give
\begin{equation}\label{eq:planar-screened-overshoot}
 \mathbb E^{x_{k,s}}(|S_{\tau_R}|-R)
 \leq\frac aR\left(1-\frac{c}{s+1}\right)+\frac{C}{A}.
\end{equation}
This is the quantitative screening estimate. The unrestricted half-plane exit has probability at least $c/(s+1)$ of lying above the corner. Except for a probability $O(1/A)$ of leaving the neighborhood, these paths force absorption on the recessed face.

Since $y_{k,s}$ has only one interior neighbor, Lemma~\ref{lem:harmonic-est}, \eqref{eq:planar-screened-overshoot}, and the bound on $R-|x_{k,s}|$ yield
\[
 \mu_R(\{y_{k,s}\})
 \leq \frac{a}{2\pi R^2}-\frac{c}{R(s+1)}+\frac{C}{RA}+\frac{C}{R^2}.
\]
Summing over $0\leq s\leq A$ and using \eqref{eq:staircase-projection-exact}, we obtain
\begin{equation}\label{eq:planar-screened-mass}
 \widehat\mu_R(\widetilde I_k)
 \leq\frac{(A+1)a}{2\pi R^2}-\frac{c\log l}{R}+\frac{C}{R}.
\end{equation}
On the other hand, the uniform measure of the projected arc is exactly
\[
 \nu_R(\widetilde I_k)
 =\frac1{2\pi}\int_{m-A}^{m}\frac{a+1}{(a+1)^2+t^2}\,dt
 =\frac{Aa}{2\pi R^2}+O(R^{-1}).
\]
In fact the error here is $O(A/R^2)$, because every point $(a+1,t)$ in the integral has radius between $R$ and $R+1$; the weaker displayed error suffices. Subtracting \eqref{eq:planar-screened-mass} gives
\[
 \nu_R(\widetilde I_k)-\widehat\mu_R(\widetilde I_k)
 \geq\frac{c\log l-C}{R}.
\]
Finally, \eqref{eq:staircase-lengths} gives $\log l=\tfrac12\log(R/k)+O(1)$. Since $k\leq\varepsilon R$, we can choose $\varepsilon$ small enough to absorb the constant error uniformly. This proves the lemma.
\end{proof}

We finish by turning these discrepancies into the full range of moment bounds. First there is an absolute constant $c>0$ such that
\begin{equation}\label{eq:planar-baseline-lower}
 W_p(\mu_R,\nu_R)\geq W_1(\mu_R,\nu_R)\geq c,\qquad R\geq1.
\end{equation}
This is Lemma~\ref{lem:uniform-quantization}.

For $1\leq p<\infty$, put $M=\min\{p,\log R\}$. If $M$ is below a sufficiently large absolute constant, \eqref{eq:planar-baseline-lower} already gives the desired conclusion. For the remaining values, we seek a block of arcs that forces displacement of order $M$ on a total mass at least $\exp(-CM)$. Taking the $p$th root of this exponentially small mass loses only a constant, because $M\leq p$. The discrepancy scale on the $k$th arc is $\log(R/k)$, so indices with $k/R$ exponentially small in $M$ give the required balance.

Accordingly, put $t=M/4$ and $K=\lfloor R e^{-2t}\rfloor$. Then $K\geq2$, $2K\leq\varepsilon R$, and there are at least $cR e^{-2t}$ indices $k\in[K,2K]$. Each satisfies $\log(R/k)\geq t$. Applying the two preceding lemmas to these arcs gives
\[
 W_p(\mu_R,\nu_R)^p
 \geq c^p R^p\sum_{k=K}^{2K}\left(\frac{ct}{R}\right)^{p+1}
 \geq c^p t^{p+1}e^{-2t},
\]
where the absolute constant may be decreased from line to line. Taking the $p$th root and using $t\geq1$ and $t\leq p/4$, we find
\[
 W_p(\mu_R,\nu_R)\geq ct\,t^{1/p}e^{-2t/p}\geq cM.
\]
Together with \eqref{eq:planar-baseline-lower}, this is equivalent to
\[
 W_p(\mu_R,\nu_R)\geq c\min\{p,1+\log R\}.
\]
The case $p=\infty$ follows by taking $p\to\infty$. This completes the proof in dimension two.

\section{\texorpdfstring{Bounds in dimension $d\geq3$}{Bounds in dimensions 3 and higher}}\label{sec:higher}
\subsection{\texorpdfstring{Upper bound for $W_p(\mu_R^{(d)},\nu_R^{(d)})$ when $d\geq3$}{Upper bound in dimensions 3 and higher}}
\label{subsec:higher-upper}

The planar proof converted a small logarithmic potential into a small
transport displacement by applying the Hilbert transform.  We follow the
same strategy in higher dimensions.  The logarithmic potential is replaced
by the Newtonian potential, and the Hilbert transform is replaced by an
operator on the sphere.  Its output is a tangent vector field whose
divergence describes the discrepancy between our two measures.  Moving
mass along this vector field will give the desired coupling.

We first smooth and project the discrete harmonic measure.  In this
subsection, let $b_d=8d$, let $X\sim\mu_R^{(d)}$, and let $U^{(d)}$ be
independent of $X$ and uniform on $B(0,b_d)$.  Define
\[
 Z^{(d)}:=X+U^{(d)},\qquad
 \widehat Z^{(d)}:=R\frac{Z^{(d)}}{|Z^{(d)}|},
\]
and write $\eta_R^{(d)}$ and $\widehat\eta_R^{(d)}$ for their laws.
The value assigned to the projection at zero is immaterial, since
$Z^{(d)}$ has a density.  The fixed smoothing radius $b_d$ is chosen large
enough to cover the mesh of boundary vertices in every direction.  It
depends only on $d$ and does not affect the order of our estimates.
Since $R\leq |X|<R+1$,
\begin{equation}\label{eq:higher-smoothing-cost}
 |\widehat Z^{(d)}-X|\leq 2b_d+1,
 \qquad
 W_p(\mu_R^{(d)},\nu_R^{(d)})
 \leq 2b_d+1+W_p(\widehat\eta_R^{(d)},\nu_R^{(d)}).
\end{equation}
For $R$ bounded by a constant depending only on $d$, the trivial estimate
$W_p\leq2R+1$ proves the required upper bound.  We may therefore assume
throughout this subsection that $R\geq4b_d+4$.

\begin{lemma}\label{lem:higher-density}
There exist constants $0<c_d<C_d<\infty$ such that
\[
 c_d\leq\frac{d\widehat\eta_R^{(d)}}{d\nu_R^{(d)}}\leq C_d.
\]
\end{lemma}

\begin{proof}
The Lebesgue density of $\eta_R^{(d)}$ at $z$ is
\[
 \frac{1}{|B(0,b_d)|}
 \sum_{y\in\partial V_R^{(d)}}
       \mu_R^{(d)}(\{y\})\mathbf1_{\{|z-y|<b_d\}}.
\]
There are at most $C_d$ lattice points in $B(z,b_d)$.  The upper estimate
for the mass of a boundary vertex from Section~2 therefore bounds this
density by $C_dR^{1-d}$.  Moreover, its support lies in the shell
$R-b_d\leq|z|\leq R+b_d+1$.  Integrating along a radial line, with the
Jacobian $(r/R)^{d-1}$, proves the upper bound for the density on the
sphere.

For the lower bound, fix $\xi\in\partial B(0,R)$ and choose a nearest
lattice point $x$, so that $|x-\xi|\leq\sqrt d/2$.  Starting at $x$,
move along a coordinate of maximal absolute value, towards the origin
if $x$ is outside the ball and away from the origin if $x$ is inside.
At each step choose such a coordinate afresh.  While the norm is at
least $2\sqrt d$, each step changes it in the chosen direction by at
least $1/(2\sqrt d)$.  Thus the path crosses the sphere after at most
$d+1$ steps.  The exterior vertex of the crossing edge is a vertex
$y\in\partial V_R^{(d)}$ satisfying
\[
 |y-\xi|\leq d+1+\frac{\sqrt d}{2}\leq3d<b_d/2.
\]
Consequently, whenever $|r-R|\leq b_d/4$, the point $r\xi/R$ lies in
$B(y,b_d)$.  The lower estimate for $\mu_R^{(d)}(\{y\})$ shows that the
Lebesgue density is at least $c_dR^{1-d}$ along this radial interval.
Integrating again proves the lower bound.  Finally,
$\nu_R^{(d)}$ has constant surface density of order $R^{1-d}$, giving
the stated normalization.
\end{proof}

For $d\geq3$, the Newtonian potential of a finite signed measure
$\sigma$ is
\[
 U^\sigma(y):=\int_{\mathbb R^d}|y-z|^{2-d}\,d\sigma(z),
\]
whenever the integral exists. On $\partial B(0,R)$, the potential of the uniform measure is $U^{\nu_R^{(d)}}=R^{2-d}$. Here is the elementary form of Newton's theorem that gives this identity. Inside the sphere the potential is harmonic and rotationally invariant, so it is constant; its value at the origin is $R^{2-d}$. It is continuous up to the sphere because its singularity is integrable there: a surface shell at distance $s$ contributes at most a constant times $s^{2-d}s^{d-2}\,ds=ds$. Thus the same value holds on the boundary. Our next goal is to show that the potential of $\widehat\eta_R^{(d)}$ differs from this constant by at most $C_dR^{1-d}$.

\begin{lemma}\label{lem:higher-potential}
For every $R\geq4b_d+4$,
\[
 \sup_{|y|=R}
 \big|U^{\widehat\eta_R^{(d)}}(y)-R^{2-d}\big|
 \leq C_dR^{1-d}.
\]
\end{lemma}

\begin{proof}
We estimate the effect of smoothing first, and then the effect of
projection.  Set
\[
 \Psi^{(d)}(w):=\mathbb E|w-U^{(d)}|^{2-d}
 =\begin{cases}
 |w|^{2-d},&|w|\geq b_d,\\[2pt]
 \displaystyle\frac d2b_d^{2-d}
       -\frac{d-2}{2}b_d^{-d}|w|^2,&|w|\leq b_d.
 \end{cases}
\]
The outside branch follows from the mean-value property, applied to the harmonic function $u\mapsto|w-u|^{2-d}$ on $B(0,b_d)$. The inside branch follows by solving the radial Poisson equation and matching the value and first derivative at $b_d$.  For $|y|=R$, put $\Psi_y^{(d)}(z)=\Psi^{(d)}(y-z)$.
Taylor expansion outside a fixed neighborhood of $y$, and boundedness
inside that neighborhood, give
\begin{equation}\label{eq:higher-discrete-error}
 |\Delta^\square\Psi_y^{(d)}(z)|
 \leq\frac{C_d}{(1+|z-y|)^{d+2}}.
\end{equation}
Indeed, the odd Taylor terms cancel between opposite neighbors, and
the sum of the second-order terms vanishes because $|w|^{2-d}$ is
harmonic away from zero.  Its fourth derivatives are
$O_d(|w|^{-d-2})$.

The discrete Green representation from Section~2 now gives
\begin{equation}\label{eq:higher-dynkin}
 U^{\eta_R^{(d)}}(y)-R^{2-d}
 =\sum_{z\in V_R^{(d)}}
       G_{V_R^{(d)}}(z,0)\Delta^\square\Psi_y^{(d)}(z).
\end{equation}
Here $\Psi_y^{(d)}(0)=R^{2-d}$ because $R>b_d$.  The boundary Green estimate
from Section~2 is
\[
 G_{V_R^{(d)}}(z,0)
 \leq C_dR^{1-d}(R-|z|+1),\qquad R/2\leq|z|<R.
\]
If $|z-y|\leq R/2$, then $|z|\geq R/2$ and
$R-|z|\leq|y-z|$.  Hence the contribution of these vertices to the
absolute value of \eqref{eq:higher-dynkin} is at most
\[
 C_dR^{1-d}\sum_{z\in\mathbb Z^d}(1+|z-y|)^{-d-1}
 \leq C_dR^{1-d}.
\]
For the remaining vertices, \eqref{eq:higher-discrete-error} is at
most $C_dR^{-d-2}$.  Also,
\[
 \sum_{z\in V_R^{(d)}}G_{V_R^{(d)}}(z,0)
 =\mathbb E^0\tau_R^{(d)}\leq(R+1)^2,
\]
by optional stopping for $|S_n|^2-n$.  Thus the remaining contribution
is $O_d(R^{-d})$.  We have proved
\begin{equation}\label{eq:higher-unprojected-potential}
 \sup_{|y|=R}
 \big|U^{\eta_R^{(d)}}(y)-R^{2-d}\big|
 \leq C_dR^{1-d}.
\end{equation}

To estimate the change under projection, fix $|y|=R$ and write
$r=|Z^{(d)}|$, $q=r/R$, and
$s=|y-\widehat Z^{(d)}|$.  The exact identity
\[
 |y-Z^{(d)}|^2=q s^2+(r-R)^2
\]
is useful here: the displacement is radial, so its effect away from
the singularity is smaller than that of an arbitrary displacement.
Since $|r-R|\leq b_d+1$ and $1/2\leq q\leq3/2$, the mean value theorem
gives, for $s>0$,
\begin{equation}\label{eq:higher-projection-kernel}
 \big||y-Z^{(d)}|^{2-d}-s^{2-d}\big|
 \leq\frac{C_d}{R}s^{2-d}
       +C_d\min\{s^{2-d},s^{-d}\}.
\end{equation}
For clarity, one obtains this by first removing the factor
$q^{(2-d)/2}$, whose difference from one is $O_d(R^{-1})$, and then
comparing $(s^2+(r-R)^2/q)^{(2-d)/2}$ with $s^{2-d}$.

For $d\geq3$, the surface area of a shell of chordal distances
$[s,s+ds]$ from $y$ on $\partial B(0,R)$ is at most
$C_ds^{d-2}ds$.  Using the upper density bound in
Lemma~\ref{lem:higher-density}, the expectation of the right side of
\eqref{eq:higher-projection-kernel} is at most
\[
 C_dR^{1-d}\left[
 \frac1R\int_0^{2R}1\,ds
 +\int_0^1 1\,ds+\int_1^{2R}s^{-2}\,ds\right]
 \leq C_dR^{1-d}.
\]
Together with \eqref{eq:higher-unprojected-potential}, this proves
the lemma.
\end{proof}

We can now explain precisely how a small potential gives a coupling.
Write $S=\partial B(0,1)$, and let $f_R$ be
the density, with respect to $\nu_1^{(d)}$, of
$\widehat Z^{(d)}/R$.  Lemma~\ref{lem:higher-density} gives
$c_d\leq f_R\leq C_d$.  By Lemma~\ref{lem:higher-potential},
\begin{equation}\label{eq:higher-scaled-potential}
 \mathcal U_R(\theta):=\int_S|\theta-\phi|^{2-d}
                   (f_R(\phi)-1)\,d\nu_1^{(d)}(\phi),
 \qquad \|\mathcal U_R\|_\infty\leq C_d/R.
\end{equation}
The power of $R$ in the last estimate comes from multiplying the
physical potential by $R^{d-2}$ when the sphere is rescaled.

We use differential operators on the sphere only in the following concrete sense. If $u$ is smooth on $S$ and $\widetilde u$ is a smooth extension to a neighborhood of $S$, its tangential gradient is
\[
 \nabla_Su(\theta)=(I-\theta\theta^{\mathsf T})\nabla\widetilde u(\theta).
\]
It is independent of the extension. The divergence of a tangent vector field $J$ is characterized by integration by parts:
\[
 \int_S v\,\operatorname{div}_S J\,d\nu_1^{(d)}
 =-\int_S\langle\nabla_Sv,J\rangle\,d\nu_1^{(d)},
 \qquad \Delta_S=\operatorname{div}_S\nabla_S.
\]
The inverse of $-\Delta_S$ below is taken on functions of mean zero; its explicit expansion is recalled in Appendix~\ref{app:spherical-transport}. Consider the tangent vector field
\[
 J_R:=\nabla_S(-\Delta_S)^{-1}(f_R-1).
\]
Its defining property is
$\operatorname{div}_S J_R=1-f_R$.  Thus $J_R$ describes a flow of
mass from the uniform density to $f_R$.  The spherical estimate
proved in Appendix~\ref{app:spherical-transport} gives
\begin{equation}\label{eq:higher-flux-estimates}
 \|J_R\|_{L^p(\nu_1^{(d)})}\leq\frac{C_dp}{R}
 \quad(1\leq p<\infty),\qquad
 \|J_R\|_\infty\leq\frac{C_d(1+\log R)}{R}.
\end{equation}
The first estimate is the higher-dimensional analogue of the
Hilbert-transform estimate in Section~3.  The second estimate uses
the fact that $f_R$ is bounded as well as the smallness of its
potential.

Solving a divergence equation and integrating its velocity is a standard way to obtain transport estimates; see, for instance, \cite{Peyre} for the quadratic case. For completeness, the conversion from \eqref{eq:higher-flux-estimates}
to transportation is particularly simple.  If $f_R$ is smooth, put
\[
 \rho_t=1+t(f_R-1),\qquad v_t=J_R/\rho_t,\qquad 0\leq t\leq1.
\]
Then $\partial_t\rho_t+\operatorname{div}_S(\rho_tv_t)=0$.
This equation expresses conservation of mass along the flow; the change-of-variables calculation is given in Lemma~\ref{lem:spherical-flow}. Since $v_t$ is tangent, its trajectories remain on the sphere. Consequently, the flow with velocity $v_t$, started with distribution
$\nu_1^{(d)}$, has distribution $\rho_t\nu_1^{(d)}$ at time $t$ and
$f_R\nu_1^{(d)}$ at time one.  Since $\rho_t\geq\min\{1,c_d\}>0$,
Minkowski's inequality bounds the $L^p$ norm of the length travelled
by
\[
 \int_0^1\left(\int_S|J_R|^p\rho_t^{1-p}\,d\nu_1^{(d)}\right)^{1/p}dt
 \leq C_d\|J_R\|_{L^p(\nu_1^{(d)})}.
\]
The same argument bounds the longest trajectory by
$C_d\|J_R\|_\infty$.  For a merely bounded density, smooth it with
the Poisson kernel on the sphere and pass to a weak limit of these
couplings; the details are included in the appendix.  This is why
the lower density bound in Lemma~\ref{lem:higher-density} is useful:
it keeps the velocity of this flow uniformly controlled.

Euclidean distance is at most spherical distance, and rescaling the
sphere multiplies all distances by $R$.  It follows from
\eqref{eq:higher-flux-estimates} that
\[
 W_p(\widehat\eta_R^{(d)},\nu_R^{(d)})
 \leq C_d\min\{p,1+\log R\},\qquad1\leq p\leq\infty.
\]
Finally, \eqref{eq:higher-smoothing-cost} absorbs the bounded cost of
smoothing and projection, and proves the desired upper bound.

\subsection{\texorpdfstring{Lower bound for $W_p(\mu_R,\nu_R)$ when $d\geq3$}{Lower bound in dimensions 3 and higher}}
We suppress the superscript $(d)$ throughout this subsection. As in the planar case, let $\widehat\mu_R$ be the radial projection of $\mu_R$ onto $\partial B(0,R)$. If $|x|\geq R$ and $|y|=R$, then
\[
\left|R\frac{x}{|x|}-y\right|\leq |x-y|.
\]
Applying this inequality to any coupling shows that
\[
W_p(\mu_R,\nu_R)\geq W_p(\widehat\mu_R,\nu_R).
\]
Our strategy is the same as in dimension two: we find disjoint parts of the sphere that receive too little discrete harmonic measure. Some of the continuous harmonic measure in each such set must then be coupled to discrete mass outside it. In higher dimensions, the steps in the lattice boundary are separated by approximately spherical interfaces. Accordingly, the arcs used in the planar proof are replaced by thin annuli on the sphere.

Write $n=\lfloor R\rfloor$, and retain the integers $m_k$ and $l_k=m_k-m_{k-1}$ defined in the planar proof. We only use $k\geq2$, so the exceptional definition $m_0=0$ plays no role. For integers $2\leq k\leq\varepsilon R$, where $\varepsilon>0$ will be chosen sufficiently small depending only on $d$, put
\[
a_k=n-k,\qquad r_k=\sqrt{R^2-a_k^2}.
\]
The same formulas define $a_k$ and $r_k$ at the neighbouring indices $1$ and $\lfloor\varepsilon R\rfloor+1$. These radii describe the cross-sections of the ball by consecutive coordinate planes. Since $m_k$ is the largest integer strictly smaller than $r_k$, we have $0<r_k-m_k\leq1$. In particular,
\[
r_k-r_{k-1}=l_k+O(1),\qquad
r_k^2=(R-n+k)(R+n-k),\qquad
r_k-r_{k-1}=\frac{2a_k+1}{r_k+r_{k-1}}.
\]
It follows that, uniformly in this range of $k$,
\begin{equation}\label{eq:terrace-sizes}
r_k\asymp_d\sqrt{Rk},\qquad
l_k\asymp_d\sqrt{R/k},\qquad
\frac{r_k}{R}\asymp_d l_k^{-1},\qquad
r_{k+1}-r_k\asymp_d l_k.
\end{equation}
We will only use radii $R$ larger than a fixed dimensional constant. By decreasing $\varepsilon$, we may suppose that every $l_k$ in question is as large as any fixed dimensional constant required below.

Before choosing the annuli, recall why the square-root window is useful. In a window of radial width $w$ next to a step, the curvature error per lattice point is of order $w/l_k$, and the probability of leaving the local neighbourhood contributes an error of order $1/w$. After summing across the window, these errors are of order $w^2/l_k+1$, apart from the common factor measuring the area of the interface. The screening contribution, in contrast, sums like $\sum_{s\leq w}(s+1)^{-1}$ and gains a factor $\log w$. We therefore put
\[
w_k:=\sqrt{l_k},
\]
so that the summed errors stay bounded while the screening gain grows logarithmically. The estimates below make this comparison precise.

\begin{figure}[htbp]
\centering
\begin{tikzpicture}[x=1.12cm,y=1.12cm,>=stealth,font=\small]
  \fill[blue!3] (0,0)--(5,0) arc[start angle=0,end angle=90,radius=5]--cycle;
  \draw[->,black!65] (0,0)--(5.65,0) node[right] {$x_1$};
  \draw[->,black!65] (0,0)--(0,5.4) node[above] {$|z|$};
  \node[anchor=north east] at (-0.02,-0.02) {$0$};
  \draw[blue!55!black,thick] (5,0) arc[start angle=0,end angle=90,radius=5];
  \node[blue!55!black,anchor=south west] at (1.4,4.85) {$\partial B(0,R)$};
  \draw[black!35,dashed] (3,0)--(3,4.35);
  \draw[black!35,dashed] (4,0)--(4,4.35);
  \node[anchor=north] at (3,-0.1) {$a_k$};
  \node[anchor=north] at (4,-0.1) {$a_k+1$};
  \draw[black!35,dashed] (0,4)--(3,4);
  \fill[blue!55!black] (3,4) circle[radius=1.5pt];
  \node[anchor=east] at (-0.08,4) {$r_k$};
  \draw[black!35,dashed] (0,0)--(4,3.2);
  \draw[black!35,dashed] (0,0)--(4,3.9);
  \draw[red!70!black,line width=2pt] (4,3.2)--(4,3.9);
  \fill[red!70!black] (4,3.2) circle[radius=1.6pt];
  \fill[red!70!black] (4,3.9) circle[radius=1.6pt];
  \node[red!70!black,anchor=west] at (4.15,3.59) {$\{a_k+1\}\times D_k$};
  \draw[blue!75!black,line width=2.6pt]
    (3.904344047,3.123475238)
    arc[start angle=38.65980825,end angle=44.27477570,radius=5];
  \fill[blue!75!black] (3.904344047,3.123475238) circle[radius=1.7pt];
  \fill[blue!75!black] (3.580000699,3.490500682) circle[radius=1.7pt];
  \draw[->,blue!75!black,thick] (4,3.55)--(3.739624518,3.318916760);
  \node[blue!75!black,anchor=north east] at (3.52,3.10) {$\widetilde I_k$};
  \draw[blue!75!black,thin] (3.47,3.12)--(3.73,3.33);
  \draw[black!45,thin] (4.02,3.2)--(4.48,2.78);
  \node[anchor=west] at (4.48,2.78) {$r_k-w_k$};
  \draw[black!45,thin] (4.02,3.9)--(4.48,4.24);
  \node[anchor=west] at (4.48,4.24) {$r_k-A_d$};
\end{tikzpicture}
\caption{A meridian cross-section of the annular construction. The red segment represents the annulus $D_k$ in the plane $x_1=a_k+1$; radial projection $\Phi_k$ sends it to the blue arc representing $\widetilde I_k$. Every point of the blue arc has first coordinate strictly between $a_k$ and $a_k+1$. Rotation about the $x_1$-axis gives the picture in dimension three; in higher dimensions, the circles of latitude are replaced by $(d-2)$-dimensional spheres. Lengths are schematic, with the annular width enlarged for visibility.}
\label{fig:annulus}
\end{figure}
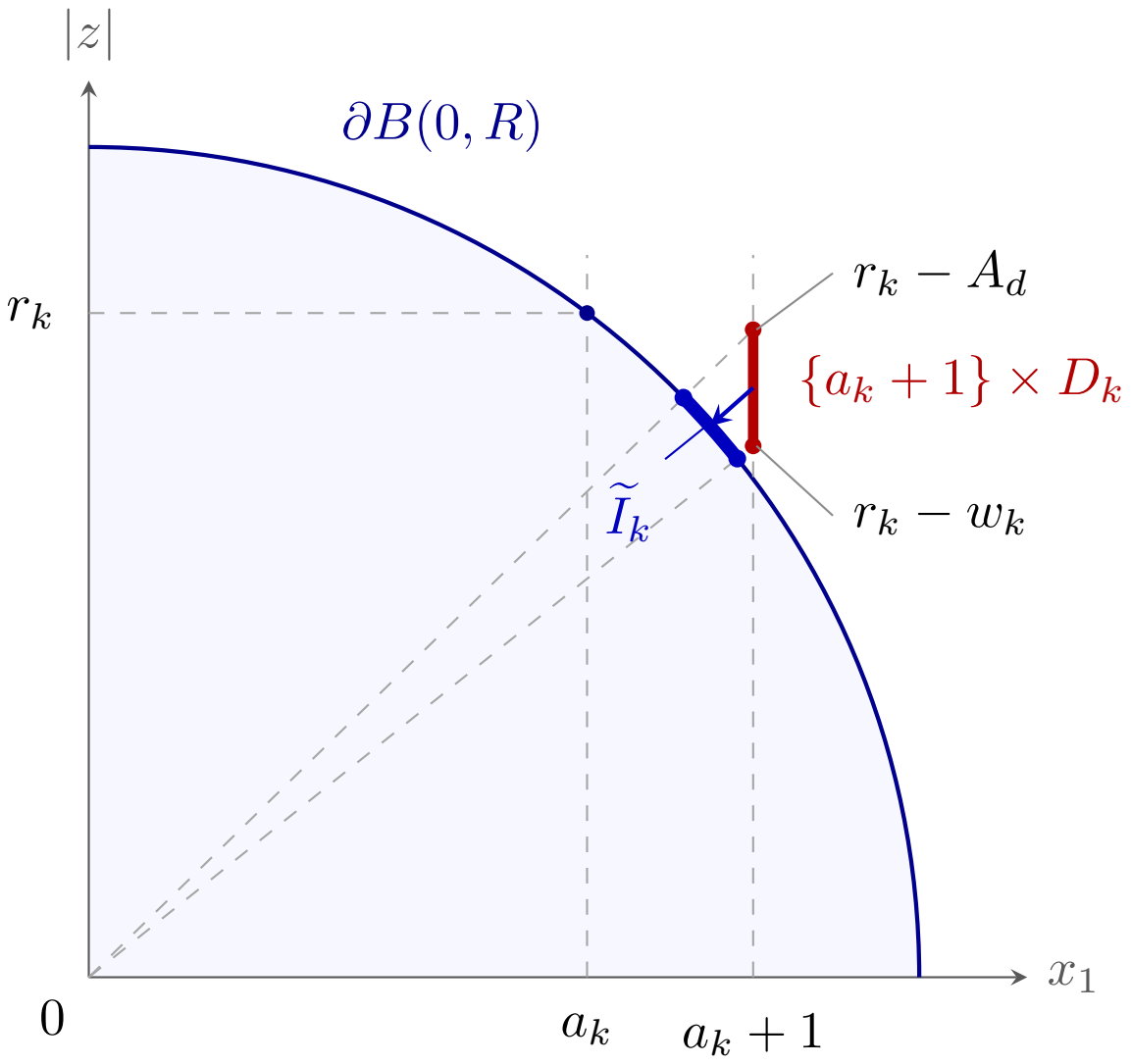

For $z\in\mathbb R^{d-1}$, let
\[
\Phi_k(z)=R\frac{(a_k+1,z)}{\sqrt{(a_k+1)^2+|z|^2}}.
\]
Fix a sufficiently large constant $A_d$, and consider the annulus
\[
D_k=\{z\in\mathbb R^{d-1}:r_k-w_k\leq |z|\leq r_k-A_d\},
\qquad \widetilde I_k=\Phi_k(D_k).
\]
For $z\in D_k$, the point $(a_k,z)$ lies inside the ball, while $(a_k+1,z)$ lies outside it. Moreover, the first coordinate of $\Phi_k(z)$ lies strictly between $a_k$ and $a_k+1$. Indeed, its upper bound follows from $|(a_k+1,z)|>R$, and its lower bound follows by squaring and using $|z|<r_k$. Therefore the annuli $\widetilde I_k$ are disjoint.
The construction is illustrated in Figure~\ref{fig:annulus}.

\suppressfloats[t]

There is an additional benefit to this choice of annuli: their projected discrete mass has an exact description. If $y\in\partial V_R$ projects into $\widetilde I_k$, then $R\leq |y|\leq R+1$ and
\[
a_k<y_1< a_k+2.
\]
Consequently $y_1=a_k+1$. Since radial projection is one-to-one on this plane, we obtain
\begin{equation}\label{eq:annular-discrete-mass}
\widehat\mu_R(\widetilde I_k)=\sum_{z\in D_k\cap\mathbb Z^{d-1}}\mu_R(\{(a_k+1,z)\}).
\end{equation}
Also, every point $y=(a_k+1,z)$ in this sum has exactly one neighbour in $V_R$, namely $x=(a_k,z)$. To see this, note that $|z|\geq r_k-w_k>r_{k-1}+1$ once $l_k$ is sufficiently large. Thus moving $y$ by one unit in a tangential direction still leaves it outside the ball.

\begin{lemma}\label{lem:terrace-screening}
There are constants $c_d,C_d>0$ such that, for the points in \eqref{eq:annular-discrete-mass}, writing $s=r_k-|z|$, we have
\begin{equation}\label{eq:screening-pointwise-high}
\mu_R(\{(a_k+1,z)\})
\leq \frac{1}{\sigma_{d-1}R^{d-1}}
\left(\frac{a_k}{R}-\frac{c_d}{s+1}+\frac{C_d}{w_k}\right),
\end{equation}
where $\sigma_{d-1}=|\partial B(0,1)|$.
\end{lemma}
\begin{proof}
We explain the screening effect quantitatively. To simplify the formulas in this proof, write $a=a_k$, $r=r_k$, $w=w_k$ and $x=(a,z)$. Let $\sigma$ be the first time that the random walk reaches the plane $\{u_1=a+1\}$, and let $T$ be its first exit time from $B(x,8w)$. The half-space escape estimate in Lemma~\ref{lem:axis-halfspace} gives
\begin{equation}\label{eq:local-exit-error}
\mathbb P^x(T\leq\sigma)\leq C_d/w.
\end{equation}
The numerical factor $8$ is inessential; any fixed sufficiently large factor gives the same estimate.

Within $B(x,8w+1)$, the only possible first coordinates of a boundary point of the ball are $a$ and $a+1$. To verify this, choose $\varepsilon$ so small that
\[
r-r_{k-1}>20w+2,\qquad r_{k+1}-r>20w+2.
\]
These inequalities follow from \eqref{eq:terrace-sizes}, because both differences are comparable to $l_k=w^2$. The tangential norm of a point in the neighbourhood lies between $r-9w-1$ and $r+8w+1$. Therefore all such points with first coordinate at least $a+1$ lie outside the ball, and all those with first coordinate at most $a-1$ lie inside it. Here the first coordinates remain positive, since $a\asymp R$ and $w=O(R^{1/4})$. A boundary vertex can thus have first coordinate only $a$ or $a+1$. In particular, a walk that exits the ball only after leaving this neighbourhood must have $T\leq\sigma$. Its contribution to any expectation of the overshoot $|S_{\tau_R}|-R\in[0,1]$ is therefore at most $C_d/w$.

For a nearby boundary point with first coordinate $a+1$, expanding the square of its norm gives
\[
|S_{\tau_R}|-R=\frac aR+O_d(w^{-1}).
\]
For a nearby boundary point with first coordinate $a$, the same calculation gives
\[
0\leq |S_{\tau_R}|-R\leq C_d/w.
\]
For clarity, the error in either calculation is bounded by
\[
C_d\left(\frac{r w}{R}+\frac{w^2+1}{R}\right)\leq C_d/w;
\]
the last inequality follows from \eqref{eq:terrace-sizes} and $l_k\leq C\sqrt R$.

It remains to show that the walk has a substantial chance of exiting on the recessed part, where the first coordinate is $a$. Put $v=z/|z|$. By the half-space tail estimate in Lemma~\ref{lem:axis-halfspace},
\[
\mathbb P^x\big((S'_{\sigma}-z)\cdot v\geq s+1\big)
\geq \frac{c_d}{s+1},
\]
where $S'_j$ denotes the last $d-1$ coordinates of $S_j$. On this event, the tangential coordinate immediately before the final step to the plane has norm at least
\[
|z|+s+1=r+1.
\]
Thus the walk must already have left the ball before time $\sigma$. If it has also remained in $B(x,8w)$ up to this time, its exit point has first coordinate $a$. Subtracting \eqref{eq:local-exit-error} yields
\[
\mathbb P^x\big(\tau_R<T,\ (S_{\tau_R})_1=a\big)
\geq \frac{c_d}{s+1}-\frac{C_d}{w}.
\]
Since $a/R$ is bounded below by a positive constant, the preceding overshoot estimates imply
\[
\mathbb E^x[|S_{\tau_R}|-R]
\leq \frac aR-\frac{c_d}{s+1}+\frac{C_d}{w}.
\]
Finally $0\leq R-|x|\leq C_d s/l_k\leq C_d/w$. The boundary Green-function expansion, together with the fact that $(a+1,z)$ has the single interior neighbour $x$, gives
\[
\mu_R(\{(a+1,z)\})
=\frac{\mathbb E^x[|S_{\tau_R}|-|x|]}{\sigma_{d-1}R^{d-1}}+O_d(R^{-d}).
\]
Absorbing the error proves \eqref{eq:screening-pointwise-high}.
\end{proof}

The leading term $a_k/R$ in \eqref{eq:screening-pointwise-high} is precisely the factor that converts area on the coordinate plane to area on the sphere. More explicitly, the surface Jacobian of $\Phi_k$ is
\[
\operatorname{Jac}\Phi_k(z)=\frac{R^{d-1}(a_k+1)}{((a_k+1)^2+|z|^2)^{d/2}}
=\frac{a_k}{R}+O_d(R^{-1}),\qquad z\in D_k.
\]
The last equality uses $R\leq |(a_k+1,z)|\leq R+1$. Hence
\begin{equation}\label{eq:continuous-annulus-mass}
\nu_R(\widetilde I_k)=\frac{1}{\sigma_{d-1}R^{d-1}}
\left(\frac{a_k}{R}|D_k|+O_d(R^{-1}|D_k|)\right).
\end{equation}

We record explicitly the elementary lattice estimates needed to compare this integral with \eqref{eq:annular-discrete-mass}. Cover each lattice point in $\mathbb R^{d-1}$ by its centred unit cube. The union of cubes meeting either boundary component of $D_k$ has volume at most $C_d r_k^{d-2}$: it is contained in two annuli of fixed dimensional width, and $w_k\ll r_k$. Consequently
\[
\left|\#(D_k\cap\mathbb Z^{d-1})-|D_k|\right|\leq C_d r_k^{d-2},
\qquad
\#(D_k\cap\mathbb Z^{d-1})\leq C_d r_k^{d-2}w_k.
\]
The same cube comparison applied to annuli with
$2^j A_d\leq r_k-|z|<2^{j+1}A_d$ shows that each such annulus, while contained in $D_k$, contains at least $c_d r_k^{d-2}2^j A_d$ lattice points. Each of these points contributes at least $(2^{j+1}A_d+1)^{-1}$ to the sum below. Summing over these disjoint annuli gives
\[
\sum_{z\in D_k\cap\mathbb Z^{d-1}}\frac{1}{r_k-|z|+1}
\geq c_d r_k^{d-2}\log w_k.
\]
Increasing the fixed constant $A_d$ first makes the cube-comparison lower bound valid; decreasing $\varepsilon$ afterwards ensures that there are sufficiently many annuli to obtain the stated logarithmic bound.

Combining these estimates with \eqref{eq:screening-pointwise-high} and \eqref{eq:continuous-annulus-mass}, we conclude that
\begin{equation}\label{eq:high-annular-deficit}
\nu_R(\widetilde I_k)-\widehat\mu_R(\widetilde I_k)
\geq \frac{r_k^{d-2}}{R^{d-1}}
\big(c_d\log l_k-C_d\big)
\geq c_d\frac{r_k^{d-2}}{R^{d-1}}\log l_k.
\end{equation}
The final inequality follows by taking $\varepsilon$ small enough. This establishes the desired discrepancy. Notice that the error obtained by summing the term $C_d/w_k$ is only of order $r_k^{d-2}/R^{d-1}$, while the screening term gains the factor $\log l_k$.

We next turn discrepancy into transportation cost. Set
\[
b_k=\frac{r_k^{d-2}}{R^{d-1}}.
\]
There is a dimensional constant $C_d$ such that, for every $t>0$,
\begin{equation}\label{eq:annular-strip}
\nu_R\{\xi\in \widetilde I_k:\operatorname{dist}(\xi,\partial B(0,R)\setminus \widetilde I_k)<t\}
\leq C_d b_k t.
\end{equation}
Indeed, $\widetilde I_k$ consists of points whose polar angle lies in a closed interval. The distance from a point of $\widetilde I_k$ to its open complement equals its distance to the nearer bounding latitude; on that latitude, a nearest point has the same tangential direction. Writing $u=|z|$, the polar angle of $\Phi_k(z)$ is $\arctan(u/(a_k+1))$, whose derivative is comparable to $R^{-1}$. The chord distance to either latitude is therefore comparable to the corresponding difference in $u$. A boundary strip of width $t$ corresponds to two radial strips of width at most $C_dt$ in $D_k$, whose total volume is at most $C_d r_k^{d-2}t$. The Jacobian is uniformly bounded, proving \eqref{eq:annular-strip} when $t\leq w_k$. For $t\geq w_k$, the same bound follows from $\nu_R(\widetilde I_k)\leq C_d b_k w_k$.

Let $(X,Y)$ be any coupling of $\widehat\mu_R$ and $\nu_R$. By \eqref{eq:high-annular-deficit}, at least $c_d b_k\log l_k$ of its mass has $Y\in \widetilde I_k$ and $X\notin \widetilde I_k$. Taking $t=c'_d\log l_k$, with $c'_d$ sufficiently small, \eqref{eq:annular-strip} shows that at least half this amount has $Y$ at distance at least $t$ from the complement of $\widetilde I_k$. On these pairs, $|X-Y|\geq t$. Since the sets $\widetilde I_k$ are disjoint, the corresponding events are disjoint. Thus, for $1\leq p<\infty$,
\begin{equation}\label{eq:high-cost-sum}
W_p(\widehat\mu_R,\nu_R)^p
\geq c_d^{p+1}\sum_{2\leq k\leq\varepsilon R}
\frac{r_k^{d-2}}{R^{d-1}}(\log l_k)^{p+1}.
\end{equation}
This argument uses only the continuous measure in the boundary strip; no density assumption on the atomic measure $\widehat\mu_R$ is needed.

We finish by evaluating a convenient part of this sum. Put $M=\min\{p,\log R\}$. We seek a block of annuli that forces displacement of order $M$ on mass at least $\exp(-C_dM)$. Its $p$-th root then costs only a dimensional constant, because $M\leq p$. Since $l_k\asymp\sqrt{R/k}$, a block with $k$ of order $R\exp(-c_dM)$ has just this displacement scale. When $M$ exceeds a sufficiently large dimensional constant, we choose $K=R\exp(-M/d)$, which also gives the required amount of mass. Then $K\leq\varepsilon R$ and $K\geq R^{1-1/d}$. For the integers $K/2\leq k\leq K$, \eqref{eq:terrace-sizes} gives
\[
\log l_k\geq c_dM,
\qquad
\sum_{K/2\leq k\leq K}\frac{r_k^{d-2}}{R^{d-1}}
\geq c_d\left(\frac KR\right)^{d/2}
=c_de^{-M/2}.
\]
Substituting these estimates in \eqref{eq:high-cost-sum} and taking the $p$-th root yields
\[
W_p(\mu_R,\nu_R)\geq c_d M^{1+1/p}e^{-M/(2p)}\geq c_dM.
\]
Here we used $M\leq p$ and $M\geq1$. The remaining bounded values of $M$, as well as the bounded radii excluded at the beginning, are covered by the uniform positive lower bound for $W_1$ in Lemma~\ref{lem:uniform-quantization}. Monotonicity in $p$ and passage to $p=\infty$ complete the lower bound.

\appendix
\section{Appendix}
\subsection{Measures, potentials, and the Hilbert transform}
\label{app:fourier}
We identify $\mathbb T$ with $[0,2\pi)$, with its endpoints identified. Our Fourier conventions are
\[
 \widehat f(m):=\frac1{2\pi}\int_0^{2\pi}f(\theta)e^{-im\theta}\,d\theta,
 \qquad
 \widehat\sigma(m):=\int_{[0,2\pi)}e^{-im\theta}\,d\sigma(\theta),
 \qquad m\in\mathbb Z,
\]
for an integrable function $f$ and a finite signed measure $\sigma$, respectively. The different normalizations make convolution with a measure particularly simple: if
$k*\sigma(\theta)=\int k(\theta-\phi)\,d\sigma(\phi)$, then
$\widehat{k*\sigma}(m)=\widehat k(m)\widehat\sigma(m)$.
The circular Hilbert transform is the operator on $L^2(\mathbb T)$ defined by
\[
 \widehat{Hf}(m)=-i\,\operatorname{sgn}(m)\widehat f(m)\quad(m\ne0),
 \qquad \widehat{Hf}(0)=0.
\]
The following identity explains why the Hilbert transform appears in the planar upper bound. The logarithmic potential averages a measure once; applying the Hilbert transform turns this average into its cumulative distribution function, up to an additive constant.

\begin{lemma}\label{lem:hilbert-cdf}
Suppose $\sigma$ is a signed measure on $\mathbb T$ with finite total variation and $\sigma(\mathbb T)=0$. Define
\[
 F_\sigma(\theta):=\sigma([0,\theta]),\qquad
 U^\sigma(\theta):=\int_{[0,2\pi)}\log|e^{i\theta}-e^{i\phi}|\,d\sigma(\phi).
\]
The integral defining $U^\sigma$ is absolutely convergent for almost every $\theta$, and $U^\sigma\in L^q(\mathbb T)$ for every $1\leq q<\infty$. Moreover,
\[
 F_\sigma-c=-\frac1\pi H(U^\sigma)\quad\text{almost everywhere},
 \qquad c:=\frac1{2\pi}\int_0^{2\pi}F_\sigma(\theta)\,d\theta.
\]
\end{lemma}
\begin{proof}
Let $k(\theta)=\log|1-e^{i\theta}|$. Its only singularity is logarithmic: $k(\theta)=\log|\theta|+O(1)$ near $0$. Consequently $k\in L^q(\mathbb T)$ for every finite $q\geq1$. By Tonelli's theorem,
\[
 \int_0^{2\pi}\int_{[0,2\pi)}|k(\theta-\phi)|\,d|\sigma|(\phi)\,d\theta
 =|\sigma|(\mathbb T)\|k\|_{L^1(\mathbb T)}<\infty.
\]
This proves almost-everywhere absolute convergence. Minkowski's integral inequality also gives
\[\|U^\sigma\|_{L^q}\leq |\sigma|(\mathbb T)\|k\|_{L^q}.\]
In particular $U^\sigma\in L^2$, so its Hilbert transform is well-defined in $L^2$.

For $0<r<1$, the power series for the logarithm yields
\[
 k_r(\theta):=\log|1-re^{i\theta}|
 =-\sum_{j=1}^{\infty}\frac{r^j}{j}\cos(j\theta)
 =-\frac12\sum_{m\in\mathbb Z\setminus\{0\}}\frac{r^{|m|}}{|m|}e^{im\theta}.
\]
As $r\uparrow1$, $k_r\to k$ in $L^1(\mathbb T)$. For completeness, when $r\geq1/2$ the identity
$|1-re^{i\theta}|^2=(1-r)^2+4r\sin^2(\theta/2)$ bounds the negative part of $k_r$ by a constant plus $|\log|\theta||$ on $[-\pi,\pi]$, while its positive part is bounded by $\log2$; dominated convergence applies. It follows that
\[
 \widehat k(m)=-\frac1{2|m|}\quad(m\ne0),\qquad\widehat k(0)=0.
\]
Since $U^\sigma=k*\sigma$, for $m\ne0$ we obtain
\[
 \widehat{H(U^\sigma)}(m)
 =-i\,\operatorname{sgn}(m)\widehat k(m)\widehat\sigma(m)
 =\frac{i}{2m}\widehat\sigma(m).
\]
On the other hand, $F_\sigma$ is bounded, and Fubini's theorem gives
\begin{align*}
 \widehat F_\sigma(m)
 &=\frac1{2\pi}\int_{[0,2\pi)}\int_\phi^{2\pi}e^{-im\theta}\,d\theta\,d\sigma(\phi)\\
 &=\frac1{2\pi}\int_{[0,2\pi)}\frac{1-e^{-im\phi}}{-im}\,d\sigma(\phi)
 =-\frac{i}{2\pi m}\widehat\sigma(m),\qquad m\ne0.
\end{align*}
Here the total mass zero assumption removes the constant term in the numerator. Thus $F_\sigma$ and $-\pi^{-1}H(U^\sigma)$ have the same nonzero Fourier coefficients. Both functions belong to $L^2(\mathbb T)$, so they differ almost everywhere by a constant. Since the Hilbert transform has mean zero, that constant is the stated $c$.
\end{proof}

\subsection{An elementary half-space hitting estimate}\label{app:axis-halfspace}
The screening argument uses the following elementary fact. We give it in a form that also applies to higher-dimensional tangential directions.
\begin{lemma}\label{lem:axis-halfspace-tail}\label{lem:axis-halfspace}
Let $S$ be simple random walk on $\mathbb Z^d$, $d\geq2$, started at $(-1,0)\in\mathbb Z\times\mathbb Z^{d-1}$, and let $\sigma$ be its first visit to $\{x_1=0\}$. For every unit vector $v\in\mathbb R^{d-1}$ and every $s\geq0$,
\[
 \mathbb P\bigl(\langle v,S_\sigma'\rangle\geq s+1\bigr)\geq\frac{c}{s+1},
\]
where $S_n'$ denotes the last $d-1$ coordinates. The constant can be taken absolute. Moreover, for $L\geq1$,
\[
 \mathbb P\!\left(\max_{0\leq n\leq\sigma}|S_n-S_0|\geq L\right)\leq C_d/L.
\]
\end{lemma}
\begin{proof}
It is convenient to run the walk in continuous time, with independent rate-one clocks for each of the two signs in each coordinate. Its sequence of visited vertices has the same law as the original walk, so hitting probabilities do not change. The first coordinate is then independent of all the other coordinates.

Let $L=\lceil8(s+1)\rceil$. By the one-dimensional gambler's-ruin formula, the first coordinate, started at $-1$, reaches $-L$ before zero with probability $1/L$. Conditional on its entire path up to that time, the tangential displacement has a symmetric distribution. Thus, with probability at least $1/(2L)$, the walk reaches the hyperplane $\{x_1=-L\}$ before $\{x_1=0\}$ and its tangential projection in direction $v$ is nonnegative.

Starting from this stopping point, let $T$ be the additional time needed for the first coordinate to hit zero. Its displacement is a martingale of variance $2t$ at time $t$. Doob's inequality therefore gives
\[
 \mathbb P(T<L^2/8)\leq
 \mathbb P\left(\sup_{0\leq u\leq L^2/8}|S_{u,1}-S_{0,1}|\geq L\right)
 \leq\frac14.
\]
For a fixed time $t$, write $Z_t$ for the additional tangential displacement in direction $v$. Independence of the coordinate walks gives
\[
 \mathbb EZ_t^2=2t,\qquad
 \mathbb EZ_t^4=12t^2+2t\sum_{j=1}^{d-1}v_j^4\leq12t^2+2t.
\]
For $t\geq L^2/8$, the Paley--Zygmund inequality applied to $Z_t^2$, followed by symmetry, implies
\[
 \mathbb P(Z_t\geq s+1)\geq c.
\]
Indeed, $s+1\leq L/8$ and hence $(s+1)^2\leq (\mathbb EZ_t^2)/16$; the ratio $(\mathbb EZ_t^2)^2/\mathbb EZ_t^4$ is bounded below uniformly in this range. The random time $T$ depends only on the first coordinate and is independent of the tangential walks. Conditioning on $T$ therefore gives the same lower bound, multiplied by $\mathbb P(T\geq L^2/8)\geq3/4$. The strong Markov property at the first visit to $\{x_1=-L\}$ completes the proof.

For the escape estimate, let $T$ be the first exit from $B(S_0,L)$ and suppose $L\geq4$. Enlarge the half-space from $\{x_1<0\}$ to $\{x_1<1\}$, and denote its exit time by $\sigma_1$. The event $T\leq\sigma$ implies $T<\sigma_1$. The projection of $S_0=(-1,0)$ onto the new boundary is $(1,0)$, at distance two from $S_0$. Thus this event also implies exit from $B((1,0),L-2)$ before $\sigma_1$. Lemma~\ref{lem:half-space}, with starting height two, bounds its probability by $C_d/L$. Increasing the constant covers $1\leq L<4$. This argument includes the possibility of leaving the auxiliary ball on the last jump to the original boundary plane.
\end{proof}

\subsection{From a Newtonian potential to transportation on the sphere}
\label{app:spherical-transport}

The purpose of this subsection is to justify the analytic step in the
higher-dimensional upper bound.  In the plane, differentiating an
inverse Laplacian after recovering a measure from its logarithmic
potential gives the Hilbert transform.  On a higher-dimensional
sphere, we will obtain an operator with the same two properties
needed here: it is bounded on $L^2$, and its kernel has suitable
size and smoothness estimates.  We derive both properties directly.

Throughout this subsection $d\geq3$, $S=\partial B(0,1)$, and
$\nu_1^{(d)}$ is normalized surface area on $S$.  All $L^p$ norms are
with respect to $\nu_1^{(d)}$.  We use the surface gradient,
divergence, and Laplacian defined in Section~\ref{subsec:higher-upper}.
The spherical distance is $d_S(\theta,\phi)=\arccos(\theta\cdot\phi)$,
the length of the shorter great-circle arc.  A spherical ball, or
cap, is a ball for this distance.  On the unit sphere, chordal and
spherical distances are comparable, with absolute constants.

For a bounded function $g$ of mean zero, define
\[
 \mathcal U(\theta):=\int_S|\theta-\phi|^{2-d}g(\phi)\,d\nu_1^{(d)}(\phi),
 \qquad J:=\nabla_S(-\Delta_S)^{-1}g.
\]
Here $(-\Delta_S)^{-1}g$ is the mean-zero solution of
$-\Delta_Su=g$.  Thus $\operatorname{div}_SJ=-g$.

\begin{lemma}\label{lem:spherical-flux}
There is a constant $C_d$ such that
\[
 \|J\|_p\leq C_dp\|\mathcal U\|_\infty,\qquad1\leq p<\infty.
\]
Moreover, for every $0<h\leq1/2$,
\[
 \|J\|_\infty
 \leq C_d\big[\|\mathcal U\|_\infty+\|g\|_\infty h\big]
                  (1+|\log h|).
\]
In particular, if $\|g\|_\infty\leq C_d$ and
$\|\mathcal U\|_\infty\leq C_d/R$, taking $h=1/R$ gives
$\|J\|_\infty\leq C_d(1+\log R)/R$ for $R\geq2$.
\end{lemma}

\begin{proof}
We first identify the operator taking $\mathcal U$ to $J$, and then estimate
it.  A spherical harmonic of degree $k$ is the restriction to $S$ of
a homogeneous harmonic polynomial of degree $k$ on $\mathbb R^d$.
The polar-coordinate formula for the Laplacian shows that
$-\Delta_S$ has eigenvalue $k(k+d-2)$ on this space.  Distinct
degrees are orthogonal by integration by parts.  They span
$L^2(S,\nu_1^{(d)})$ because polynomial restrictions are dense and
every homogeneous polynomial $p_m$ has a decomposition
\[
 p_m(x)=\sum_{j=0}^{\lfloor m/2\rfloor}|x|^{2j}h_{m-2j}(x),
\]
where $h_{m-2j}$ is homogeneous and harmonic of degree $m-2j$.
For completeness, the decomposition follows by induction on $m$:
decompose $\Delta p_m$ first and use
\[
 \Delta\big(|x|^{2j}h_k(x)\big)
 =2j(2k+2j+d-2)|x|^{2j-2}h_k(x),\qquad j\geq1,
\]
to subtract a polynomial with the same Laplacian as $p_m$.  The
remainder is harmonic.  On $S$, the factors $|x|^{2j}$ are all one.
Thus, writing $g_k$ for the orthogonal degree-$k$ component of $g$,
the mean-zero inverse used above is explicitly
\[
 (-\Delta_S)^{-1}g
 =\sum_{k\geq1}\frac{g_k}{k(k+d-2)}.
\]
The series and its gradient converge in $L^2$.  Let $\Lambda$ denote
the Dirichlet-to-Neumann operator of
the unit ball: it takes boundary values of a harmonic function to
its outward normal derivative.  Since the harmonic extension of a
degree-$k$ spherical harmonic is $r^k$ times that harmonic,
$\Lambda$ has eigenvalue $k$ on the same space.

The Newtonian single-layer operator $g\mapsto \mathcal U$ has eigenvalue
\begin{equation}\label{eq:spherical-layer-multiplier}
 \frac{d-2}{2k+d-2}
\end{equation}
on degree $k$.  Here is a way to check both the formula and its
normalization.  The layer potential is harmonic inside and outside
the sphere, continuous across it, and decays at infinity.  Its
degree-$k$ component therefore has radial factors $r^k$ inside and
$r^{-(k+d-2)}$ outside.  To see how the density determines the coefficient, use
$-\Delta|x|^{2-d}=(d-2)\sigma_{d-1}\delta_0$ and
$d\nu_1^{(d)}=dA/\sigma_{d-1}$. The negative distributional Laplacian of the layer potential is therefore the surface measure $(d-2)g\,dA$. Project onto a degree-$k$ component and integrate this Poisson equation across the shell $1-\epsilon<|x|<1+\epsilon$. After multiplication by $r^{d-1}$, the radial part integrates to the inside radial derivative minus the outside radial derivative. The angular term has a bounded integral tending to zero with $\epsilon$; this can also be seen by testing against a smooth angular function and integrating by parts. Letting $\epsilon$ decrease to zero gives
\[
 \partial_r\mathcal U_k(1-)-\partial_r\mathcal U_k(1+)=(d-2)g_k.
\]
Here $\mathcal U_k(r)$ denotes the degree-$k$ component on the sphere of radius $r$, with $\mathcal U_k(1)=\mathcal U_k$. The radial factors above now give
$(2k+d-2)\mathcal U_k=(d-2)g_k$, proving
\eqref{eq:spherical-layer-multiplier} for smooth densities.

The identity extends to $L^2$ without an additional regularity theorem. The layer kernel is nonnegative and symmetric, and its integral in either variable is one by the preceding form of Newton's theorem. Cauchy--Schwarz with this probability weight, followed by integration in the other variable, shows that the layer operator is an $L^2$ contraction. Approximation by finite sums of spherical harmonics therefore proves the same multiplier formula for every $g\in L^2$.

It follows that
\begin{equation}\label{eq:spherical-T}
 J=T\mathcal U,\qquad
 T:=\frac1{d-2}\nabla_S
       \big[\Lambda^{-1}+(\Lambda+d-2)^{-1}\big].
\end{equation}
The first inverse is zero on constants; the gradient also kills the
constant component of the second inverse.  Orthogonality and
integration by parts give
\begin{equation}\label{eq:spherical-T-L2}
 \|TF\|_2\leq C_d\|F\|_2.
\end{equation}
Indeed, the norm of the multiplier on a degree-$k$ component,
$k\geq1$, is
\[
 \frac{2k+d-2}{(d-2)\sqrt{k(k+d-2)}}\leq C_d.
\]

To see the kernel of $T$, let $P_r$ be the Poisson operator of the
unit ball, whose kernel relative to $\nu_1^{(d)}$ is
\[
 P_r(\theta,\phi)=\frac{1-r^2}{|r\theta-\phi|^d},\qquad0<r<1.
\]
It multiplies degree-$k$ spherical harmonics by $r^k$.  To justify
the integral representation, first stop the radial integral before
it reaches the boundary and put
\[
 T_\rho:=\frac1{d-2}\int_0^\rho
          (r^{-1}+r^{d-3})\nabla_SP_r\,dr,\qquad0<\rho<1.
\]
The apparent singularity at $r=0$ is harmless because
$\nabla_SP_r=O_d(r)$ there.  On degree $k\geq1$, the two radial
integrals are $\rho^k/k$ and $\rho^{k+d-2}/(k+d-2)$.  Consequently
$T_\rho\to T$ strongly in $L^2$, and the operators $T_\rho$ have the
same uniform $L^2$ bound as $T$.  Their kernels $K_\rho$ are obtained
by replacing the upper endpoint in the following integral by
$\rho$:
\begin{equation}\label{eq:spherical-T-kernel}
 K(\theta,\phi)
 =\frac1{d-2}\int_0^1(r^{-1}+r^{d-3})
                     \nabla_\theta P_r(\theta,\phi)\,dr.
\end{equation}
Here $\nabla_\theta$ means the tangential gradient in the first variable. Derivatives of vector-valued kernels are taken componentwise along the sphere. In particular, direct differentiation gives
\[
 \nabla_\theta P_r(\theta,\phi)
 =\frac{dr(1-r^2)\,[\phi-(\theta\cdot\phi)\theta]}
 {|r\theta-\phi|^{d+2}}.
\]
The vector in brackets has norm at most $|\theta-\phi|$. If $n=d-1$ is the dimension of $S$, then
\begin{equation}\label{eq:spherical-CZ-bounds}
 |K(\theta,\phi)|\leq C_d|\theta-\phi|^{-n},
 \qquad
 |\nabla_\theta K(\theta,\phi)|
       \leq C_d|\theta-\phi|^{-n-1}.
\end{equation}
We spell out the estimate.  Put $t=1-r$ and
$s=|\theta-\phi|$.  Then
$|r\theta-\phi|^2=t^2+rs^2$.  For $r\geq1/2$, direct
differentiation of the Poisson kernel gives
\[
 |\nabla_\theta P_r|\leq
       \frac{C_dt s}{(t^2+s^2)^{(d+2)/2}},
\]
and one more derivative is bounded by
\[
 C_dt\left[(t^2+s^2)^{-(d+2)/2}
       +s^2(t^2+s^2)^{-(d+4)/2}\right].
\]
Integrating in $t$ gives respectively $C_ds^{1-d}$ and
$C_ds^{-d}$.  For $r\leq1/2$, both differentiated kernels are
$O_d(r)$, which cancels the factor $r^{-1}$ in
\eqref{eq:spherical-T-kernel}.  This proves
\eqref{eq:spherical-CZ-bounds}.  The same estimates hold uniformly
for $K_\rho$.  In particular, if a function is supported away from
an open set, dominated convergence for $K_\rho$, together with the
strong $L^2$ convergence of $T_\rho$, identifies $T$ on that open
set with integration against $K$.  This is the off-diagonal kernel
representation needed below.

We next explain how these estimates imply exponential tails for
$T\mathcal U$ when $\mathcal U$ is bounded.  For a scalar function
$F$, define its spherical BMO seminorm by
\[
 \|F\|_{\mathrm{BMO}(S)}
 :=\sup_B\frac1{\nu_1^{(d)}(B)}
              \int_B|F-F_B|\,d\nu_1^{(d)},
 \qquad
 F_B:=\frac1{\nu_1^{(d)}(B)}\int_BF\,d\nu_1^{(d)},
\]
where $B$ ranges over spherical caps.  View a tangent vector as a
vector in $\mathbb R^d$ and consider each component separately.  On a small
spherical ball $B$ of radius $b$, split $\mathcal U$ into its restrictions to
$2B$ and to $S\setminus2B$.  By \eqref{eq:spherical-T-L2}, the
average absolute value on $B$ of the first part of $T\mathcal U$ is at most
\[
 \nu_1^{(d)}(B)^{-1/2}C_d\|\mathcal U\mathbf1_{2B}\|_2
 \leq C_d\|\mathcal U\|_\infty.
\]
For the second part, compare its value at a point of $B$ with its
value at the center.  The second bound in
\eqref{eq:spherical-CZ-bounds} shows that this difference is at most
\[
 C_d\|\mathcal U\|_\infty b\int_{2b}^{\pi}s^{-2}\,ds
 \leq C_d\|\mathcal U\|_\infty.
\]
Large balls are controlled directly by
\eqref{eq:spherical-T-L2}.  Thus every component of $T\mathcal U$ has BMO
seminorm at most $C_d\|\mathcal U\|_\infty$.  Its average over the whole
sphere has the same bound by Cauchy--Schwarz and
\eqref{eq:spherical-T-L2}.

We explain the passage from this mean-oscillation estimate to an
absolute tail bound, since controlling additive constants matters
here.  Cover $S$ by finitely many smooth coordinate charts defined
on fixed cubes, with surface Jacobians bounded above and below and
with both the charts and their inverses Lipschitz.  For example,
rotated pieces of the graph
$z\mapsto(z,\sqrt{1-|z|^2})$ provide such a cover.  The image of a
coordinate subcube $Q$ lies in a spherical cap $B$ with
$\nu_1^{(d)}(B)\leq C_d|Q|$.  If $H$ is the pullback of a scalar
component $F$ of $T\mathcal U$, and $H_Q$ is its Lebesgue average on
$Q$, then
\[
 \frac1{|Q|}\int_Q|H-H_Q|
 \leq\frac2{|Q|}\int_Q|H-F_B|
 \leq C_d\|F\|_{\mathrm{BMO}(S)}.
\]
The last inequality follows by the bounded Jacobian and by
enlarging the image of $Q$ to $B$.  Thus $H$ has Euclidean BMO norm
at most $C_d\|\mathcal U\|_\infty$ on its fixed coordinate cube.
Its average on that cube is also bounded by
$C_d\|\mathcal U\|_\infty$, by Cauchy--Schwarz and
\eqref{eq:spherical-T-L2}; the cube has a fixed positive volume.
Apply the Euclidean John--Nirenberg inequality
\cite{JN} after subtracting this average, and then restore the
average using its bound.  Bounded Jacobians transfer the resulting
tail estimate to the sphere.  If $\|\mathcal U\|_\infty=0$, then
$J=0$ by \eqref{eq:spherical-T} and there is nothing to prove.
Otherwise, taking the union over the finite cover and over the $d$
ambient components gives
\begin{equation}\label{eq:spherical-exp-tail}
 \nu_1^{(d)}\{|T\mathcal U|>u\}
 \leq C_d\exp\left(-\frac{c_du}{\|\mathcal U\|_\infty}\right),
 \qquad u>0.
\end{equation}
Integrating the tail yields
\[
 \|J\|_p^p
 =p\int_0^\infty u^{p-1}\nu_1^{(d)}\{|J|>u\}\,du
 \leq C_d\Gamma(p+1)(C_d\|\mathcal U\|_\infty)^p.
\]
Since $\Gamma(p+1)^{1/p}\leq Cp$ for $p\geq1$, this proves the
first assertion.

The endpoint estimate needs the additional fact that $\mathcal U$ is the
potential of a bounded density.  For
$s=|\theta-\theta'|\leq1/2$, splitting the potential integral into
the caps of radius $2s$ about these points and their complement
gives
\begin{equation}\label{eq:spherical-potential-modulus}
 |\mathcal U(\theta)-\mathcal U(\theta')|
 \leq C_d\|g\|_\infty s(1+|\log s|).
\end{equation}
The caps contribute at most $C_d\|g\|_\infty s$, because the
kernel has size $r^{2-d}$ and a surface shell has area
$O_d(r^{d-2}dr)$.  On the complement, differentiating the kernel
gives size $O_d(r^{1-d})$; its contribution is at most
$C_d\|g\|_\infty s\int_{2s}^2dr/r$.

It remains to identify the pointwise kernel formula with the
operator already defined spectrally.  For $\rho<1$, the kernel
$K_\rho$ is smooth, and its integral in $\phi$ is zero because the
Poisson operator preserves constants.  Hence
\[
 T_\rho\mathcal U(\theta)
 =\int_S K_\rho(\theta,\phi)
       [\mathcal U(\phi)-\mathcal U(\theta)]\,d\nu_1^{(d)}(\phi).
\]
The uniform kernel bound and
\eqref{eq:spherical-potential-modulus} give the integrable radial
majorant $C_d\|g\|_\infty(1+|\log s|)\,ds$ near the diagonal.
Dominated convergence as $\rho\uparrow1$ therefore identifies the
pointwise limit with the integral below.  Since $T_\rho\mathcal U$
also converges to $T\mathcal U$ in $L^2$, the two limits agree
almost everywhere:
\[
 T\mathcal U(\theta)=\int_S K(\theta,\phi)
                    [\mathcal U(\phi)-\mathcal U(\theta)]\,d\nu_1^{(d)}(\phi).
\]
The integral is absolutely convergent by
\eqref{eq:spherical-potential-modulus}.  Split it at chordal
distance $h$.  The inner part is at most
\[
 C_d\|g\|_\infty\int_0^h(1+|\log s|)\,ds
 \leq C_d\|g\|_\infty h(1+|\log h|),
\]
while the outer part is at most
\[
 C_d\|\mathcal U\|_\infty\int_h^2\frac{ds}{s}
 \leq C_d\|\mathcal U\|_\infty(1+|\log h|).
\]
This proves the second assertion and completes the proof.
\end{proof}

\begin{lemma}\label{lem:spherical-flow}
Suppose $f$ is a probability density on $S$ satisfying
$c\leq f\leq C$ for some $c>0$, and put
$J=\nabla_S(-\Delta_S)^{-1}(f-1)$.  If $f$ is smooth, there is a
coupling of $\nu_1^{(d)}$ and $f\nu_1^{(d)}$ for which the $L^p$ norm of the
spherical distance is at most
$\min\{1,c\}^{-1}\|J\|_p$, for every $1\leq p\leq\infty$.
For bounded $f$, every uniform bound obtained in this way after
Poisson smoothing passes to a coupling of $\nu_1^{(d)}$ and $f\nu_1^{(d)}$.
\end{lemma}

\begin{proof}
For smooth $f$, let $\rho_t=1+t(f-1)$ and $v_t=J/\rho_t$.
These are smooth and $\rho_t\geq c_0:=\min\{1,c\}$.  Since
$\operatorname{div}_SJ=1-f$, they solve the continuity equation
\[
 \partial_t\rho_t+\operatorname{div}_S(\rho_tv_t)=0.
\]
The ordinary differential equation with velocity $v_t$ has a smooth
flow $\Phi_t$ on the compact sphere.  Its surface Jacobian satisfies
$\frac d{dt}\operatorname{Jac}\Phi_t
=(\operatorname{div}_S v_t)\circ\Phi_t\,\operatorname{Jac}\Phi_t$,
by differentiating the coordinate Jacobian and the surface-area
factor in local coordinates.  Therefore the chain rule gives
\[
 \frac d{dt}\left[
 \rho_t(\Phi_t(x))\operatorname{Jac}\Phi_t(x)\right]
 =\left[\partial_t\rho_t+
       \operatorname{div}_S(\rho_tv_t)\right](\Phi_t(x))
       \operatorname{Jac}\Phi_t(x)=0.
\]
The product is one at time zero, so change of variables shows that
the image of $\nu_1^{(d)}$ at time $t$ has density $\rho_t$.
Let $X_t=\Phi_t(X_0)$ with $X_0\sim\nu_1^{(d)}$.
The pair $(X_0,X_1)$ is therefore the required coupling.  Its
spherical distance is bounded by the length of its trajectory, so
Minkowski's inequality gives, for finite $p$,
\[
 \begin{split}
 \big(\mathbb E d_S(X_0,X_1)^p\big)^{1/p}
 &\leq\int_0^1
       \left(\int_S|v_t|^p\rho_t\,d\nu_1^{(d)}\right)^{1/p}dt\\
 &=\int_0^1
       \left(\int_S|J|^p\rho_t^{1-p}\,d\nu_1^{(d)}\right)^{1/p}dt
 \leq c_0^{-1}\|J\|_p.
 \end{split}
\]
For $p=\infty$, every trajectory has length at most
$c_0^{-1}\|J\|_\infty$.

If $f$ is merely bounded, let $\mathcal U$ be the potential defined
above with $g=f-1$, and replace $f$ by $f_r=P_rf$, with $r<1$.
The positivity and normalization of the Poisson kernel preserve
$c\leq f_r\leq C$, and $f_r\to f$ in $L^1$ as $r\uparrow1$.
The layer potential of $f_r-1$ is $P_r\mathcal U$, by the spherical-harmonic
multipliers, and hence has supremum norm at most $\|\mathcal U\|_\infty$.
Lemma~\ref{lem:spherical-flux} therefore gives the same bounds for
all the smoothed fields.  The resulting couplings have a weakly
convergent subsequence because $S\times S$ is compact.  Its limit
has marginals $\nu_1^{(d)}$ and $f\nu_1^{(d)}$.  Finite-$p$ costs pass to the
limit by continuity of the distance on this compact space.  A
uniform bound $M$ on the longest trajectory also passes to the
limit, since the set $\{(x,y):d_S(x,y)\leq M\}$ is closed.  This
proves the final assertion, including the endpoint.
\end{proof}

\end{document}